\documentclass[reqno,11pt]{amsart}
\usepackage[letterpaper,margin=1in,footskip=0.25in]{geometry}
\usepackage[utf8]{inputenc}
\usepackage{mathptmx}
\usepackage[cal=boondoxupr]{mathalfa}
\usepackage{mathrsfs}
\usepackage{setspace, amssymb, amsthm,amsopn, amsmath, array, pdfsync, url, amsfonts, float,enumitem,microtype}
\usepackage[dvipsnames]{xcolor}
\definecolor{chianti}{rgb}{0.6,0,0}
\definecolor{meretale}{rgb}{0,0,.6}
\definecolor{leaf}{rgb}{0,.35,0}

\usepackage{comment}

\usepackage[colorlinks=true, hyperindex, citecolor=meretale, urlcolor=leaf, linkcolor=chianti]{hyperref}

\usepackage[all]{xy}
\usepackage{tikz, tikz-cd}
\usetikzlibrary{decorations.markings}
\usepackage{fancyvrb,newverbs}
\usepackage{arydshln}
\usepackage{booktabs}

\allowdisplaybreaks

\usepackage[capitalise]{cleveref}
\crefname{Theoremx}{Theorem}{Theorems}
\crefname{setting}{Setting}{Settings}
\crefname{lemma}{Lemma}{Lemmas}
\makeatletter
\crefalias{theorem}{\@currenvir}
\makeatother

\numberwithin{equation}{section}
\newtheorem{Theoremx}{Theorem}
 
\newtheorem{theorem}{Theorem}[section]
\theoremstyle{definition}
\newtheorem{setting}[theorem]{Setting}
\theoremstyle{definition}

\newtheorem{lemma}[theorem]{Lemma}
\newtheorem{notation}[theorem]{Notation}

\newtheorem{proposition}[theorem]{Proposition}

\newtheorem{corollary}[theorem]{Corollary}

\theoremstyle{definition}
\newtheorem{definition}[theorem]{Definition}
\newtheorem{remark}[theorem]{Remark}
\theoremstyle{remark}

\newcommand{\Ass}{\operatorname{Ass}}
\newcommand{\embdim}{\operatorname{emb.dim}}
\newcommand{\LT}{\operatorname{LT}}

\renewcommand{\ker}{\operatorname{ker}}

\newcommand{\Spec}{\operatorname{Spec}}
\newcommand{\ts}{\textsuperscript}

\usepackage{stmaryrd}

\newcommand{\Ht}{\operatorname{ht}}

\newcommand{\pd}{\operatorname{pd}}

\newcommand{\Ext}{\operatorname{Ext}}

\newcommand{\Hom}{\operatorname{Hom}}

\newcommand{\Char}{\operatorname{char}}

\newcommand{\A}{\mathbb{A}}
\newcommand{\ceil}[1]{\lceil #1\rceil}
\newcommand{\depth}{\operatorname{depth}}

\newcommand{\h}{\operatorname{h}}

\newcommand{\Frac}{\operatorname{Frac}}

\newcommand{\N}{\mathbb{N}}

\newcommand{\Z}{\mathbb{Z}}
\newcommand{\F}{\mathbb{F}}
\newcommand{\Q}{\mathbb{Q}}

\newcommand{\fm}{\mathfrak{m}}
\newcommand{\fp}{\mathfrak{p}}
\newcommand{\fq}{\mathfrak{q}}
\newcommand{\fa}{\mathfrak{a}}
\newcommand{\fb}{\mathfrak{b}}

\newcommand{\fn}{\mathfrak{n}}
\newcommand{\fM}{\mathfrak{M}}
\newcommand{\fP}{\mathfrak{P}}

\newcommand{\fJ}{\mathfrak{J}}
\newcommand{\fQ}{\mathfrak{Q}}

\newcommand{\floor}[1]{\left\lfloor#1\right\rfloor}
\newcommand{\rperf}
{R_{\operatorname{perf}}}

\makeatother

\makeatletter
\renewcommand*{\eqref}[1]{%
  \hyperref[{#1}]{\textup{\tagform@{\ref*{#1}}}}%
}
\makeatother

\usepackage[backend=biber, style=alphabetic, datamodel=mrnumber,sorting=anyt,maxalphanames=5,maxbibnames=99]{biblatex}
\usepackage{xurl}
\hypersetup{breaklinks=true}

\DeclareFieldFormat{mrnumber}{
  MR\addcolon\space
  \ifhyperref
    {\href{http://www.ams.org/mathscinet-getitem?mr=#1}{\nolinkurl{#1}}}
    {\nolinkurl{#1}}}

\renewbibmacro*{doi+eprint+url}{
  \iftoggle{bbx:doi}
    {\printfield{doi}}
    {}
  \newunit\newblock
  \printfield{mrnumber}
  \newunit\newblock
  \iftoggle{bbx:eprint}
    {\usebibmacro{eprint}}
    {}
  \newunit\newblock
  \iftoggle{bbx:url}
    {\usebibmacro{url+urldate}}
    {}}

\renewbibmacro{in:}{}

\begin{document}
\title{On deformation of \texorpdfstring{$F$}{F}-regularity, log terminality, and perfectoid purity}

\author[Baily]{Benjamin Baily}
\address{Department of Mathematics, University of Michigan, Ann Arbor, Mi 48109 USA}
\email{bbaily@umich.edu}
\urladdr{\url{https://bbaily.github.io/}}

\author[Simpson]{Austyn Simpson}
\address{Department of Mathematics, Bates College, 3 Andrews Rd, Lewiston, ME 04240 USA}
\email{asimpson2@bates.edu}
\urladdr{\url{https://austynsimpson.github.io/}}

\author[Smith]{Karen E. Smith}
\address{Department of Mathematics, University of Michigan, Ann Arbor, Mi 48109 USA}
\email{kesmith@umich.edu}
\urladdr{\url{https://sites.lsa.umich.edu/kesmith/}}

\begin{abstract}
We prove that strong $F$-regularity deforms in $F$-finite local rings of characteristic two and of embedding codimension two that are $\Q$-Gorenstein on the punctured spectrum. We prove that this bound is sharp via counterexamples with isolated singularities in every prime characteristic, resolving the characteristic two case left open in earlier work of A. K. Singh. We also investigate several analogous deformation questions for klt and perfectoid pure singularities.
\end{abstract}

\maketitle
\pagestyle{headings}

\section{Introduction}
The purpose of the present article is to clarify the picture of deformation of strong $F$-regularity in Noetherian local rings in the absence of $\Q$-Gorenstein hypotheses, with both new affirmative results and sharper counterexamples. Our investigation gives rise to new insights in equal characteristic zero in the case of log terminal singularities, in addition to mixed characteristic in the case of perfectoid pure singularities.

Let $(R,\fm,k)$ denote a local domain of prime characteristic $p>0$ for which the Frobenius map $F:R\to R$ is finite. The ring $R$ is said to be \emph{strongly $F$-regular} provided that for every nonzero $c\in R$, there exists a sufficiently large integer $e$ for which the map $R\hookrightarrow R^{1/p^e}$ sending $1\mapsto c^{1/p^e}$ splits. For $\Q$-Gorenstein rings, strong $F$-regularity may be thought of, via the standard reduction to prime characteristic dictionary, as the parallel notion of \emph{Kawamata log terminality} (klt) from the characteristic zero minimal model program \cite[Theorem 3.7]{HW02}.

The deformation question asks whether the existence of a nonzerodivisor $f\in R$ such that $R/fR$ is strongly $F$-regular is sufficient to conclude that $R$ itself is strongly $F$-regular. This was asked in \cite[Epilogue]{Hoc94} and has an affirmative answer if $R/fR$ is Gorenstein \cite[Theorem 4.2]{HH94}, or more generally if $R$ and $R/fR$ are $\Q$-Gorenstein \cite[Theorem 4]{AKM98}. Under similar hypotheses, the same is true for $F$-purity \cite{PS23, PST25} and for log terminality and log canonicity in characteristic zero. However, when $R$ is not $\Q$-Gorenstein then deformation of these singularities can fail \cite{Fed83,Sin99}.

Our first theorem is a deformation result without any $\Q$-Gorenstein hypotheses on the ambient ring, which we assume has characteristic two and small embedding codimension.

\begin{Theoremx} (\cref{thm:bdd-e-dim})
    Let $(R,\fm,k)$ be an $F$-finite local ring  of characteristic two such that $\dim_k \fm/\fm^2 - \dim(R)\leq 2$. If $f\in\fm$ is a nonzerodivisor such that $R/fR$ is strongly $F$-regular, then $R$ is $F$-pure. Furthermore, if $R[\frac{1}{f}]$ is $\Q$-Gorenstein,\footnote{This is satisfied, for instance, when $R$ has an isolated singularity or has dimension at most three.} then $R$ is strongly $F$-regular.\label{main-thm-emb-dim}
\end{Theoremx}

In odd characteristic, the conclusion of \Cref{main-thm-emb-dim} is false due to Singh's examples \cite{Sin99}. Singh considered rings $R=k[a,b,c,d,t]/I$ where $I$ is the ideal of $2\times 2$ minors of the matrix
\begin{equation*}
    \begin{pmatrix}
        a^2+t^m&b&d\\
        c&a^2&b^n-d
    \end{pmatrix}
\end{equation*}
and showed that, for all $p>2$ and for all values of $m$ and $n$ such that $\gcd(m,p)=1$ and $mn-m>2n$, $R/tR$ is strongly $F$-regular despite $R$ failing even to be $F$-pure.

Hara's classification \cite{Har98} of strongly $F$-regular surfaces is much more restrictive when $p=2$ than in odd characteristic; this allows us to prove \cref{main-thm-emb-dim} using an elementary Fedder-style argument on the defining equations in the case where $\dim R=3$. We include both this elementary proof and a more delicate proof in arbitrary dimension. Another critical piece of input only available in characteristic two is that $F$-purity together with $F$-rationality implies $F$-regularity for $\Q$-Gorenstein rings (see \cite[Theorem B]{DSPS25b} and \cref{lem:F-pure-F-rational}).

\cref{main-thm-emb-dim} admits an adaptation to a statement in mixed characteristic concerning \emph{perfectoid purity}, an analogue of $F$-purity introduced in \cite{BMPSTWW26}.

\begin{Theoremx} (\Cref{thm:perfd-pure-emb-dim-2})\label{main-thm-perfd-purity-emb-dim}
    Let $(R,\fm, k)$ be a $2$-torsion-free local ring of mixed characteristic $(0,2)$ such that $2\in\fm\smallsetminus\fm^2$ and $\dim_k \fm/\fm^2 - \dim(R)\leq 2$. If $R/2R$ is $F$-pure, Cohen--Macaulay, $F$-finite, and normal, then $R$ is perfectoid pure.
\end{Theoremx}
Previously, deformation of perfectoid purity had been established for complete intersections in arbitrary residual characteristic \cite[Theorem 6.6]{BMPSTWW26}; see also \cite{BDSW25,IS25}.

 In the other direction, we investigate the sharpness of these results by finding counterexamples in larger embedding codimension, even in (residual) characteristic two. Indeed, we find an infinite family of finite type $\Z$-algebras, each of which serves as a counterexample to $F$-regular deformation in \emph{every} prime characteristic.

\begin{Theoremx} (\Cref{cor:isolated})\label{thm:main-theorem-a}
    For each prime $p>0$, there exists a three-dimensional $F$-finite non-$F$-pure local ring $(R,\fm,k)$ of characteristic $p$ with an isolated singularity which admits a nonzerodivisor $f\in \fm$ such that $R/fR$ is strongly $F$-regular. Moreover, $R$ can be taken to be the localization of a finitely generated $\N$-graded $k$-algebra and $f$ a positive degree element.
\end{Theoremx}
In characteristic two, there is an additional constraint for such an example: $F$-regular surface singularities over an algebraically closed field of characteristic two are (formally) toric by \cite[Remark 2.11.8]{LMM25}.
    
    For a family witnessing the conclusion of \cref{thm:main-theorem-a}, let $n\geq 2$ and $m\geq 3$ be integers and let $R = k[x,y,z,u,v,t]/I$ where $I$ is the ideal generated by the $2\times 2$ minors of the matrix $$\begin{pmatrix}
        x+t^m&z&v&y^{2n}+t^{m(2n-1)}y\\
        y&x&z^{2n}+t^{m(2n-1)}z&u
    \end{pmatrix}.$$
    Then $R/tR$ is strongly $F$-regular, and $R_\fp$ is regular for all prime ideals $\fp\neq(x,y,z,u,v,t)$ whenever $p\nmid 2n-1$. However, $R$ is not $F$-pure provided that\footnote{See \cref{thm:non-F-pure-isolated} for a more precise list of conditions on $n$, $m$, and $p$.} $mn\geq 14$. Showing that $R$ is not $F$-pure is by far the most demanding aspect, and relies on finding a specific ideal $J$ and an element $g\not\in J$ in the Frobenius closure of $J$. Our treatment of this example appears in \cref{sec:second matrix}. We present another family in \cref{sec:first matrix} which satisfies all of the conclusions of \cref{thm:main-theorem-a} except for the isolated singularity condition, but whose non-$F$-purity is less technical to verify.
    
    Perhaps surprisingly, the exact situation encountered in \Cref{thm:main-theorem-a} (that is, when $R$ has an isolated singularity and $R/fR$ is $\Q$-Gorenstein) can only occur when $\dim R = 3$; in larger dimensions, being Gorenstein in sufficiently high codimension will force $R$ to be $\Q$-Gorenstein whenever $R/fR$ is.\footnote{Note that, with the notation of \cref{thm:main-theorem-a}, $R/fR$ is $\Q$-Gorenstein as it is a rational surface singularity, hence has torsion (finite) divisor class group by \cite{Lip69}.} See \Cref{thm:Q-gorenstein-deformation} and compare with \cite[Theorem 18]{Kol13}.

    In equal characteristic zero, it has long been known that Kawamata log terminality does not deform. Using the construction of \cref{sec:first matrix}, we exhibit this failure for a toric special fiber. We even show that the ambient ring $R$ is not of \emph{log canonical type} in the sense of de Fernex--Hacon \cite{dFH09}.
    
\begin{Theoremx}(\cref{thm:not-lc-type})\label{thm:lc-type-intro}
    Let $k$ be an algebraically closed field of characteristic zero. There exists a three-dimensional $\N$-graded finitely generated $k$-algebra $R$ which is not of log canonical type, but which has a homogeneous nonzerodivisor $f\in R_+$ such that $R/fR$ is toric and, in particular, Kawamata log terminal.
\end{Theoremx}

Finally, using similar determinantal constructions as in \cref{sec:first matrix,sec:second matrix} and \cite{Sin99}, we show that $F$-purity of $R/pR$ does not guarantee perfectoid purity of $R$ outside of the hypotheses of \cref{main-thm-perfd-purity-emb-dim}.

\begin{Theoremx} (\cref{thm:perfd-pure-example})\label{thm:perfd-pure-intro}
    For each prime integer $p>0$, there exists a complete two-dimensional normal local domain $(R,\fm)$ of mixed characteristic $(0,p)$ which is not perfectoid pure, but such that $R/pR$ is $F$-pure. Moreover, $R$ is $\Q$-Gorenstein.
\end{Theoremx}

\subsection*{Notation and conventions}
Let $k$ be a field of characteristic $p>0$ such that $[k^{1/p}:k]<\infty$, and let $R=\bigoplus\limits_{i\geq 0} R_i$ be an $\N$-graded domain finitely generated over $k=R_0$. For an ideal $I\subseteq R$, define the \emph{Frobenius closure} of $I$ to be the ideal $I^F$ consisting of elements $r\in R$ for which $r^{q}\in I^{[q]}$ for all $q=p^e\gg 0$. The \emph{tight closure} of $I$ is the ideal $I^*$ consisting of those $r\in R$ such that there exists a nonzero $c\in R$ for which $cr^q\in I^{[q]}$ for all $q=p^e\gg 0$. We say that $R$ is \emph{$F$-pure} (resp. \emph{weakly $F$-regular}) if $I=I^F$ (resp. $I=I^*$) for all ideals $I\subseteq R$. In our $\N$-graded setting, the notions of weak and strong $F$-regularity coincide \cite[Corollary 4.3]{LS99}.

\subsection*{Acknowledgments} We are grateful to Alessandro De Stefani, Jack Jeffries, Devlin Mallory, and Thomas Polstra for helpful discussions.

\subsection*{AI Disclosure}
The mathematical content of Sections \ref{sec:first matrix}, \ref{sec:second matrix}, and \ref{sec:emb-dim} was obtained in late 2025 without the use of generative AI. Since then, we have made a number of improvements and additions through interactions with generative AI which we summarize below.
\begin{enumerate}[label=(\Roman*)]
    \item OpenAI's GPT-6.2 Astra was prompted to find a counterexample to perfectoid pure deformation. After seeing an initial draft of this paper, the model suggested a variant of the cover used in \cref{thm:f-pure-f-regular-characterization} to find such a counterexample which we present in \cref{sec:mixed}. The authors identified a more conceptual argument using ideas from \cite{MMRGS26} rather than the characteristic zero input in the model's proof. 
    \item A strategy for classifying in \cref{sec:zero} when the complex model of the rings in \cref{sec:first matrix} is log canonical or log terminal was initially suggested by GPT-6 Astra. The strategy involved an identification of these rings with a polyhedral section ring as in \cite{AH06}. We then substantially reworked this using instead a technique analogous to the mixed characteristic cover of \cref{sec:mixed}.
    \item Finally, GPT-6.3 Astra and Claude Opus 5.6 were used in several rounds of proofreading; the final writing, however, is due to the authors who assume all responsibility for correctness.
\end{enumerate}  

\section{A non-isolated singularity}\label{sec:first matrix}
All statements in this section are in reference to the following notation.
\begin{setting}\label{setting:notation}
     Let $k$ be a field of characteristic $p>0$ and let $S = k[x,y,z,u,v,t]$. Set $R = R_{m,n} = S/I$ where $I$ is the ideal of $2\times 2$ minors of the matrix $$\fM_{m,n} =\begin{pmatrix}
        x+t^m&z&v&y^{2n}\\
        y&x&z^{2n}&u
    \end{pmatrix}$$ for integers $m\geq 2,n\geq 1$. For convenience, we label the generators of $I$:
\begin{align*}
g_{12} &= x^2+xt^m-yz,  &  g_{13} &= xz^{2n} - yv +z^{2n}t^m,  &  g_{14} &= xu - y^{2n+1} + ut^m,\\
g_{23} &= xv - z^{2n+1},  &  g_{24} &= xy^{2n} - zu,  &  g_{34} &= (yz)^{2n} - uv.
\end{align*}
The ring $R$ is graded by setting the degrees $\deg(x)=\deg(y)=\deg(z)=m$, $\deg(u)=\deg(v)=2mn$, and $\deg(t)=1$. Set $\fm = (x,y,z,u,v,t) = R_+$, the homogeneous maximal ideal of $R$. Consider the ideal $J = (x^2, y^2, u-v)S$ and the element $f = xyut^{m-1}\in S$; our goal is to find conditions on $n$, $m$, and $p$ under which $\bar{f}\in \bar{J}^F\smallsetminus \bar{J}$ where bars denote the relevant images in $R=S/I$. 
\end{setting}

\begin{lemma}\label{lem:toric-section}
    For each $m\geq 2, n\geq 1$ and for all characteristics $p > 0$, the element $t\in R$ is a nonzerodivisor and $R/tR$ is a normal toric surface singularity. In particular, $R/tR$ is strongly $F$-regular.
\end{lemma}
\begin{proof}
 Let $S'=k[x,y,z,u,v,y',u',v',t]$ and let $\fp$ denote the (prime) ideal of $2\times 2$ minors of the generic $2\times 4$ matrix $$\begin{pmatrix}
     y'&z&v&u'\\
     y&x&v'&u
 \end{pmatrix}.$$ 
 Since $R':=S'/\fp$ is a six-dimensional Cohen--Macaulay ring and $R\cong R'/(y'-x-t^m,v'-z^{2n},u'-y^{2n})$, we have that $\dim R\geq 3$. From the  surjection $$k[x,y,z]/(x^{4n+2},y^{2n+1},z^{2n+1})\twoheadrightarrow R/(t,u,v)$$ we see that $\dim(R) \leq 3$, thus $R$ is Cohen--Macaulay of dimension 3 and $t,u,v$ is a homogeneous system of parameters for $R$. In particular, $t$ is a nonzerodivisor on $R$. 
 
 Since $(R/tR)_u$ and $(R/tR)_v$ are regular, it follows that $R/tR$ is normal and hence a domain by the $\N$-grading. Now let $T = k[ab, a^{4n}, b^{4n}]$ and consider the surjection
\begin{align*}
    R/tR\cong\frac{k[x,y,z,u,v]}{I_2\begin{pmatrix}
    x & z & v & y^{2n}\\
    y & x & z^{2n} & u
\end{pmatrix}}\twoheadrightarrow k[(ab)^{2n+1},a^{4n+1}b,ab^{4n+1},a^{4n(2n+1)},b^{4n(2n+1)}]\cong T^{(2n+1)}
\end{align*}
to the $(2n+1)\ts{st}$ Veronese subring of the toric ring $T$, mapping variables to their corresponding generator. Since this is a surjection of two-dimensional domains, it is an isomorphism. It follows that $R/tR$ is strongly $F$-regular by \cite{Smi00}.
\end{proof}

\begin{lemma}\label{lem:not-in-J}
    For all primes $p\geq 2$, all $m\geq 2$, and all $n\geq 1$, we have $f\notin I+J$.
\end{lemma}
\begin{proof}
Suppose that we had \[f = \alpha x^2 + \beta y^2 + \gamma(u-v) + \sum_{i,j}\delta_{ij}g_{ij}\in I+J.\] By making the identification $k[x,y,z,u,v,t]\cong \bigoplus_{l=0}^{m-1}t^lk[x,y,z,u,v, t^m]$ and projecting onto $t^{m-1}k[x,y,z,u,v,t^m]$, we can without loss of generality assume $t^{m-1}\mid \alpha,\beta,\gamma,\delta_{ij}$, hence $xyu\in I+J$. 

Set $\tau:= t^m$. Using the relations provided by $I$, we can define new generators $h_{ij}$ so that we still have $I+J =  (h_{12},\dots, h_{34})+J$:
\begin{align*}
h_{12} &:= x\tau-yz  &  h_{13} &:= xz^{2n} - yu +z^{2n}\tau  &  h_{14} &:= xu + u\tau\\
h_{23} &:= xu - z^{2n+1}  &  h_{24} &:= zu  &  h_{34} &:= u^2.
\end{align*}
Since 
\[k[x,y,z,u,v, \tau]/(I+J)\cong k[x,\dots, u, \tau]/(x^2, y^2, h_{12},\dots, h_{34})\]
we can work instead in the ring $\widetilde{S}:=k[x,\dots, u, \tau]$ with the $\Z^2$-grading 
\begin{equation}\label{eqn:grading}
\deg(x) = \deg(\tau)=(2,1),\quad\deg(y)=(2,0),\quad \deg(z) = (2,2),\quad \deg(u) = (4n,4n+1).
\end{equation}
The ideal $I+J$ is homogeneous with respect to the grading in \eqref{eqn:grading}; we check that $xyu$ does not belong to the component of $I+J$ in degree $\deg(xyu) = (4n+4,4n+2)$. 
We have
\[
(I+J)_{(4n+4,4n+2)} = (x^2,h_{12})\widetilde{S}_{(4n,4n)}+y^2 \widetilde{S}_{(4n,4n+2)}+h_{13}\widetilde{S}_{(2,1)}+(h_{14},h_{23})\widetilde{S}_{(2,0)} + h_{24}\widetilde{S}_{(2,-1)}+h_{34}\widetilde{S}_{(4-4n,-4n)}.
\]
Noting that 
\[\widetilde{S}_{(4n,4n)} = \text{span}(z^{2n}),\quad \widetilde{S}_{(2,0)} = \text{span}(y),\quad \widetilde{S}_{(2,1)} = \text{span}(\tau, x),\quad \widetilde{S}_{(4n,4n+2)}=\widetilde{S}_{(2,-1)} = \widetilde{S}_{(4-4n,-4n)} = (0),\] we may write $({I}+{J})_{(4n+4,4n+2)}$ as the span of the elements
\begin{equation}\label{eqn:span_of_I+J}
    \{{x^2z^{2n},xz^{2n}\tau - yz^{2n+1}}, {x^2z^{2n}-xyu+xz^{2n}\tau},{xz^{2n}\tau - yu\tau + z^{2n}\tau^2}, {xyu+yu\tau},{xyu-yz^{2n+1}}\}.
\end{equation}
Use the generators $x^2z^{2n}, xz^{2n}\tau-yz^{2n+1}, xyu+yu\tau$ to rewrite
\eqref{eqn:span_of_I+J} as
\[
\{{x^2z^{2n},xz^{2n}\tau - yz^{2n+1}}, {xyu-yz^{2n+1}},{yz^{2n+1} - yu\tau + z^{2n}\tau^2}, {xyu+yu\tau}\}.
\]
Rewrite again using $xyu+yu\tau, xyu-yz^{2n+1}$, yielding the spanning set
\begin{equation}\label{eqn:simplified_span}
\{{x^2z^{2n}, xz^{2n}\tau - yz^{2n+1}}, {xyu-yz^{2n+1}}, {2xyu+z^{2n}\tau^2}, {xyu+yu\tau}\}.
\end{equation}
While \eqref{eqn:simplified_span} has five elements, adjoining $xyu$ to \eqref{eqn:simplified_span} yields a six-dimensional vector space spanned by monomials; we conclude that $xyu\notin (I+J)_{(4n+4,4n+2)}$.
\end{proof}

\begin{lemma}\label{lem:ceiling-bound}
    Let $m\geq 2$ and $n\geq 1$ be integers and let $p> 0$ be a prime integer. Then the inequality
\begin{equation}\label{eqn:assumption}
    p + 1 < \left\lceil\frac{p}{m}\right\rceil + 2\left\lceil\frac{p}{2n+1}\right\rceil
    \end{equation}    
holds if and only if $n=1$ and either
    \begin{enumerate}[label=(\roman*)]
        \item $m=2$ and $p\geq 5$ or
        \item $m=3$ and $p\equiv 1\bmod 3$.
    \end{enumerate}
\end{lemma}
\begin{proof}
There are four cases to consider; we will repeatedly use the inequality $$\left\lceil\frac{M}{N}\right\rceil\leq \dfrac{M+N-1}{N}.$$

First suppose that $m=2$ and $n\geq 2$. For primes $p\leq 7$ direct calculation shows that \eqref{eqn:assumption} fails. Suppose then $11\leq p$. Then $9p+21\leq 10p+10$ so 
\begin{align*}
    p+1\geq \frac{9p+21}{10} = \frac{p+1}{2} +2\cdot \frac{p+4}{5}\geq \left\lceil\frac{p}{2}\right\rceil+2\left\lceil\frac{p}{5}\right\rceil\geq \left\lceil\frac{p}{2}\right\rceil+2\left\lceil\frac{p}{2n+1}\right\rceil.
\end{align*}

Now suppose $m=3$ and $n\geq 2$. If $p\in\{2,3\}$ then the claim is true, so let $p\geq 5$. Then
\begin{align*}
    p+1\geq \frac{11p+34}{15}=\dfrac{p+2}{3}+2\cdot \dfrac{p+4}{5}\geq \left\lceil\frac{p}{3}\right\rceil+2\left\lceil\frac{p}{2n+1}\right\rceil.
\end{align*}
Similarly, if $m\geq 4$ and $n\geq 1$ then one checks the negation of \eqref{eqn:assumption} directly for $p\leq 11$. If $13\leq p$ then
\begin{align*}
    p+1\geq \frac{11p+25}{12}=\frac{p+3}{4}+2\cdot \frac{p+2}{3}\geq \left\lceil\frac{p}{4}\right\rceil+2\left\lceil\frac{p}{3}\right\rceil\geq\left\lceil\frac{p}{m}\right\rceil+2\left\lceil\frac{p}{2n+1}\right\rceil.
\end{align*}

Finally, suppose that $n=1$. If $p\in \{2,3\}$ then \eqref{eqn:assumption} is false. If $m=2$ then \eqref{eqn:assumption} holds for $p=5$ and also for $p\geq 7$ since
\begin{align*}
    \left\lceil\frac{p}{2}\right\rceil+2\cdot\left\lceil\frac{p}{3}\right\rceil\geq \frac{p}{2}+\frac{2p}{3}=\frac{7p}{6}>p+1.
\end{align*}
On the other hand if $m=3$, then the conclusion follows at once from
$$3\cdot\left\lceil\frac{p}{3}\right\rceil=\begin{cases}
    p+2: &p\equiv 1\bmod 3\\
    p+1: & p\equiv 2\bmod 3.
\end{cases}$$
\end{proof}

\begin{theorem}\label{prop:not-F-pure}
Let $m\geq 2$ and $n\geq 1$. Suppose that one of the following holds:
\begin{enumerate}[label=(\roman*)]
    \item $4\leq mn$,
    \item $p<5$, or
    \item $m=3$ and $p\equiv 2\bmod 3$.
\end{enumerate}
    Then $R_{m,n}$ is not $F$-pure. 
\end{theorem}
\begin{proof}
Each assumption implies by \cref{lem:ceiling-bound} that 
\begin{equation}
    p + 1 \geq \left\lceil\frac{p}{m}\right\rceil + 2\left\lceil\frac{p}{2n+1}\right\rceil.\label{eqn:negation}
\end{equation}
We show that $f^p \in I + J^{[p]}$; combined with \cref{lem:not-in-J} this will show that $JR_{m,n}$ is not Frobenius closed. Writing     
    \(
        \alpha = \floor{\frac{(m-1)p}{m}}
    \), we compute
\[f^p\equiv x^py^pu^{p-\alpha}t^{(m-1)p-m\alpha}(y^{2n+1}-xu)^\alpha \bmod g_{14}.\]
    We prove that $x^{p}y^pu^{p-\alpha}(xu, y^{2n+1})^\alpha \subseteq I+J^{[p]}$. To see this, let $a + b = \alpha$, and suppose first that $(2n+1)b\geq p$. It follows that $p + (2n+1)b \geq 2p$, so
\[
x^{p+a}y^{p+b + 2nb}u^{p+a-\alpha} \equiv 0\bmod y^{2p}.
\]
On the other hand, if $(2n+1)b < p$ then let $\beta=\floor{\frac{2n(p-(2n+1)b)}{2n+1}}$. We claim that
\begin{equation}\label{eqn:numerics}
    a + 2nb + \beta \geq p
\end{equation}
under our current assumptions on $p,m,n,$ and $b$. To see this, we have
\[
a + 2nb + \floor{\frac{2n(p-(2n+1)b)}{2n+1}} = a + 2nb + \floor{\frac{2np}{2n+1}} - \floor{\frac{2n(2n+1)b}{2n+1}} = a + \floor{\frac{2np}{2n+1}}.
\]
The assumption that $(2n+1)b < p$ implies that $b \leq \left\lceil\frac{p}{(2n+1)}\right\rceil - 1$, hence $a  = \alpha - b \geq \alpha + 1 - \left\lceil\frac{p}{2n+1}\right\rceil$, so it remains to show that
\[
p - \left\lceil\frac{p}{m}\right\rceil + 1 - \left\lceil\frac{p}{2n+1}\right\rceil + \floor{\frac{2np}{2n+1}} \geq p,
\]
or equivalently that 
\[
\floor{\frac{2np}{2n+1}}+1\geq \left\lceil\frac{p}{m}\right\rceil + \left\lceil\frac{p}{2n+1}\right\rceil.
\]
We may rewrite $\floor{\frac{2np}{2n+1}} = p - \left\lceil\frac{p}{2n+1}\right\rceil$; the bound \eqref{eqn:numerics} now follows from the bound \eqref{eqn:negation}.

We now return to the verification that $x^{p}y^pu^{p-\alpha}(xu, y^{2n+1})^\alpha \subseteq I+J^{[p]}$. In what follows, let $c = x + t^m$. Using the inequalities $p - b \geq 2nb$ and $p-b\geq p-(2n+1)b$, we see that
\begin{align*}
x^{p+a}y^{p+b + 2nb}u^{p+a-\alpha}&\equiv x^{p+a-b}y^{p+b}z^bu^p&\bmod g_{24}\\
&\equiv x^{p+a-b}y^{p+b}z^bv^p&\bmod (u-v)^p\\
&\equiv x^{p+a-b}y^pz^{(2n+1)b}v^{p-b}c^{b}&\bmod g_{13}\\
&\equiv x^{p+a+2nb}y^{p-(2n+1)b}v^{p-b}c^{(2n+2)b}&\bmod g_{12}\\
&\equiv x^{p+a+2nb}v^{2nb}z^{2n(p-(2n+1)b)}c^{p+b}&\bmod g_{13} \\
&\equiv x^{p+a+2nb + \beta}v^{2nb + \beta}z^{2n(p-(2n+1)b)-(2n+1)\beta}c^{p+b}&\bmod g_{23}\\
&\equiv 0&\bmod x^{2p}
\end{align*}
where the final equivalence follows from \eqref{eqn:numerics}. Combined with \cref{lem:not-in-J}, this shows that $\bar{f}\in \bar{J}^F\smallsetminus \bar{J}$ and hence $R$ is not $F$-pure.
\end{proof}

\begin{theorem}\label{theorem:not-f-regular}
    For each prime $p>0$, and every $m\geq 3$, $n\geq 1$, the ring $R_{m,n}$ is not $F$-regular.
\end{theorem}
\begin{proof}
    By \cref{prop:not-F-pure}, the only remaining case to consider is $R_{3,1}$ when $p\equiv 1\bmod 3$. Let $e\geq 1$ and let $q=p^e$. Write $\alpha=\frac{2q+1}{3}$ and $c=x+t^3$. Then \cref{setting:notation} specializes to $f=xyut^2$ and
\begin{align*}
g_{12} &= cx-yz,  &  g_{13} &= cz^2-yv,  &  g_{14} &= cu-y^3,\\
g_{23} &= xv - z^{3},  &  g_{24} &= xy^{2} - zu,  &  g_{34} &= y^2 z^2 - uv.
\end{align*}
We will show that $f^{q+1}\in I+J^{[q]}$. As in the proof of \cref{prop:not-F-pure}, the equivalence
\begin{align*}
    f^{q+1} & \equiv x^{q+1}y^{q+1}u^{q+1-\alpha}(y^3-xu)^\alpha t \bmod g_{14}
\end{align*}
reduces the problem to showing that
\begin{align}
    x^{q+1+a}y^{q+1+3b}u^{q+1-b}t\in I+J^{[q]}\label{eqn:not-f-regular-1}
\end{align}
whenever $a+b=\alpha$. There are again two cases. If $b\geq \frac{q+1}{3}$ then $q+1+3b>2q$ so \eqref{eqn:not-f-regular-1} holds. On the other hand, if $b<\frac{q+1}{3}$ then 
\begin{equation}
    q+a+\alpha+1\geq 2q.\label{eqn:not-f-regular-2}
\end{equation}
This allows us to compute
\begin{align*}
    x^{q+1+a}y^{q+1+3b}u^{q+1-b}t&\equiv x^{q+1+a-b}y^{q+1+b}z^b u^{q+1}t&\bmod g_{24}\\
    &\equiv x^{q+1+a-b}y^{q+1+b}z^b uv^{q}t&\bmod (u-v)^q\\
    &\equiv x^{q+1+a-b}y^{b+1}z^{2q+b} uc^q t&\bmod g_{13}\\
    &\equiv x^{q+2+a} z^{2q-1}u c^{q+b+1}t &\bmod g_{12}\\
    &\equiv x^{q+a+\alpha+1}v^{\alpha-1} z u c^{q+b+1}t&\bmod g_{23}\\
    &\equiv 0&\bmod x^{2q}
\end{align*}
where the final equality follows from \eqref{eqn:not-f-regular-2}. Combined with \cref{lem:not-in-J}, we have that $\overline{f}\in \overline{J}^*\smallsetminus \overline{J}$ so that $R$ is not $F$-regular.
\end{proof}

\begin{theorem}\label{thm:f-pure-f-regular-characterization}
    \hspace{.5cm}
    
    \begin{enumerate}[label=(\alph*)]
        \item The ring $R_{m,n}$ is strongly $F$-regular if and only if $m=2$, $n=1$, and $p\geq 5$.\label{thm:characterization-F-regular}
        \item The ring $R_{m,n}$ is $F$-pure and not strongly $F$-regular if and only if $m=3$, $n=1$, and $p\equiv 1\bmod 3$.\label{thm:characterization-F-pure}
    \end{enumerate}
\end{theorem}
\begin{proof}
    Consider the hypersurface $A:=\frac{k[a,b,c,d,t]}{(t^2+ab^3-cd^3)}$, which admits the $\Z\oplus \Z/2\Z$-grading
    \begin{align}
        \deg(a)=(-3,1),\quad \deg(b)=(1,1),\quad \deg(c)=(-3,0),\quad \deg(d)=(1,0),\quad \deg(t) = (0,0). \label{thm:characterization-F-regular-grading}
    \end{align}
    Consider the map $\varphi:R_{2,1}\to A$ defined by 
    \begin{align}
        x\mapsto ab^3,\quad y\mapsto b^2 cd, \quad z\mapsto abd^2, \quad u\mapsto b^6 c^2, \quad v\mapsto a^2 d^6, \quad t\mapsto t.\label{thm:characterization-F-regular-map}
    \end{align}
    Note that $\varphi$ is well-defined because $$\varphi(I)=I_2\begin{pmatrix}
        cd^3&abd^2&a^2 d^6&b^4c^2d^2\\
        b^2 cd&ab^3&a^2b^2d^4&b^6 c^2
    \end{pmatrix}.$$
    We now check that $\varphi$ gives an isomorphism $R_{2,1}\cong A_{(0,0)}$. Let $C=k[a,b,c,d,t]$ with the grading specified in \eqref{thm:characterization-F-regular-grading}. A monomial $a^{i_1}b^{i_2}c^{i_3}d^{i_4}$ has degree zero if and only if $i_2+i_4=3(i_1+i_3)$ and $i_1+i_2$ is even. We therefore identify $$C_{(0,0)}=k[t,ab^3,cd^3,abd^2,b^2cd,a^2 d^6,b^6 c^2].$$ The relation $cd^3=t^2+ab^3$ shows that the map \eqref{thm:characterization-F-regular-map} is a surjection onto $A_{(0,0)}$ which has dimension three; for instance, the elements $t,b^2cd$, and $b^6 c^2$ are algebraically independent. Hence $R_{2,1}\cong A_{(0,0)}$.
    
    Now note that $A_{(0,0)}$ is a direct summand of $A$, which when $p\geq 5$ is $F$-regular by \cite[Theorem 3.11]{MP25} since $b(t^2+ab^3-cd^3)^{p-1}\not\in(a,b,c,d,t)^{[p]}$ and since $A_b$ is regular. Combined with \cref{prop:not-F-pure}, this proves \ref{thm:characterization-F-regular}.

    Similarly, consider the hypersurface $B:=\frac{k[a,b,c,d,t]}{(t^3+ab^3-cd^3)}$. One can then verify mutatis mutandis that under the same grading \eqref{thm:characterization-F-regular-grading} we have $R_{3,1}\cong B_{(0,0)}$. Note that $B$ is $F$-pure precisely when $p\equiv 1\bmod 3$, which is then inherited by the direct summand $B_{(0,0)}$. Combined with \cref{prop:not-F-pure,theorem:not-f-regular}, this proves \ref{thm:characterization-F-pure}.
\end{proof}

Finally we verify that $R_{m,n}$ is strongly $F$-regular away from its homogeneous maximal ideal.
\begin{proposition}\label{prop:singular-locus}
    For each $m\geq 2$ and $n\geq 1$ and for all characteristics $p>0$, the localization $R_\fp$ is an $F$-regular complete intersection for all prime ideals $\fp\in \Spec(R)\smallsetminus\{\fm\}$.
\end{proposition}
\begin{proof}
Let $\fa$ be the (radical) ideal defining the singular locus of $R$. Note that $R[\frac{1}{u}]\cong k[y,u,t][\frac{1}{u}]$ and $R[\frac{1}{v}]\cong k[z,v,t][\frac{1}{v}]$ so $u,v\in \fa$. As $u$ and $v$ are units in $R[\frac{1}{y}]$ and $R[\frac{1}{z}]$ respectively, we also have $y,z\in \fa$. 

To finish our computation of $\fa$, we use the Jacobian criterion. The image of $I$ in $S/(u,v,y,z)$ is $(x^2+xt^m)$ so $\fa = (x^2+xt^m,y,z,u,v)$; let $\fp = (x,y,z,u,v)$ and $\fq = (x+t^m,y,z,u,v)$ be the two components. Working in $R_\fp=S_\fp/IS_\fp$, we see that $u=\frac{y^{2n+1}}{x+t^m}$ and $x=\frac{yz}{x+t^m}$ and one verifies that the generators $g_{23}, g_{24},$ and $g_{34}$ for $IS_\fp$ are redundant. It follows that $R_\fp$ is isomorphic to the hypersurface $$R_\fp\cong \frac{B}{((x+t^m)z^{2n}-yv)}$$ where $B$ is the regular local ring $B=\frac{k(t)[x,y,z,v]_{(x,y,z,v)}}{(x(x+t^m)-yz)}.$ The completion is therefore $$\widehat{R_\fp}\cong\dfrac{k(t)\llbracket y,z,v \rrbracket}{(sz^{2n}-yv)}$$ where $s$ is a unit of $k(t)\llbracket y,z,v\rrbracket$. Since $\widehat{R_{\fp}}$ is an $A_{2n-1}$ singularity it is $F$-regular, hence so too is $R_\fp$ by \cite[Corollary 3.12]{MP25}. Similarly, working in $R_\fq = S_\fq/IS_\fq$, we can use the relations $v=\frac{z^{2n+1}}{x}$ and $y^{2n}=\frac{zu}{x}$ to identify $$\widehat{R_\fq}\cong\frac{k(t)\llbracket y,z,u\rrbracket}{(sy^{2n}-zu)}$$ where $s$ is a unit of $k(t)\llbracket y,z,u\rrbracket$. The proof is complete by openness and homogeneity of the strongly $F$-regular locus. 
\end{proof}

\section{Proof of \texorpdfstring{\cref{thm:main-theorem-a}}{Theorem C}}\label{sec:second matrix}

\begin{setting}\label{setting:notation-isolated}
     Let $k$ be a field of characteristic $p>0$ and let $S = k[x,y,z,u,v,t]$. Set $R = R_{m,n} = S/I$ where $I$ is the ideal of $2\times 2$ minors of the matrix $$\fM_{m,n} =\begin{pmatrix}
        x+t^m&z&v&y^{2n}+t^{m(2n-1)}y\\
        y&x&z^{2n}+t^{m(2n-1)}z&u
    \end{pmatrix}$$ for integers $m\geq 2,n\geq 1$. The ring $R$ is graded by setting the degrees $\deg(x)=\deg(y)=\deg(z)=m$, $\deg(u)=\deg(v)=2mn$, and $\deg(t)=1$. Set $\fm = (x,y,z,u,v,t) = R_+$, the homogeneous maximal ideal of $R$. Consider the ideal $J = (x^2, y^2, u-v)S$ and the monomial $f = xyut^{m-1}\in S$. Letting $c_1:=x+t^m$, $c_2 := y^{2n-1}+t^{m(2n-1)}$, and $c_3:=z^{2n-1}+t^{m(2n-1)}$, we label the generators of $I_2(\fM_{m,n})$ as follows:
\begin{align*}
g_{12} &= c_1x-yz, & g_{13} &= zc_1c_3-yv,&  g_{14} &= c_1u-y^2c_2,\\
g_{23} &= z^2c_3-xv,&  g_{24} &= zu-xyc_2,  &  g_{34} &= vu-yzc_2c_3.
\end{align*}
\end{setting}
The verification that $R/tR$ is $F$-regular is identical to that in \cref{sec:first matrix} as the two matrices agree modulo $t$.
\begin{lemma}
    For each $m\geq 2, n\geq 1$ and for all characteristics $p > 0$, the element $t\in R$ is a nonzerodivisor and $R/tR$ is a normal toric surface singularity. In particular, $R/tR$ is strongly $F$-regular.
\end{lemma}

\begin{lemma}\label{lem:not-in-J-isolated}
    For all primes $p\geq 2$, all $m\geq 2$, and all $n\geq 1$, we have $f\notin I+J$. 
\end{lemma}
\begin{proof}
As in \Cref{lem:not-in-J}, it suffices to show that $xyu\notin I+J$. Make the substitutions $\tau:= t^m, u = v$ and work in the ring $k[x,y,z,\tau,u]$ with the graded reverse lexicographic order $x>y>z>\tau>u$ and 
\[\deg(x)=\deg(y)=\deg(z)=\deg(\tau)=1,\qquad \deg(u) = 2n.\] First suppose $n\geq 2$. We will show that $f':=xyu\notin \fa$, where $\fa = (x^2, y^2, h_{12},\dots, h_{34})$ and
\begin{align*}
    &h_{12} = x\tau-yz\\
    &h_{13}=zc_1c_3 - yu = z(x+\tau)(z^{2n-1}+\tau^{2n-1})-yu\\
    &h_{14} = c_1u = (x+\tau)u\\
    &h_{23} = z^2c_3-xu = z^{2n+1}+z^2\tau^{2n-1}-xu\\
    &h_{24} = xy\tau^{2n-1} -zu\\
    &h_{34}=yzc_2c_3 - u^2.
\end{align*}
As $f'$ is homogeneous of degree $2n+2$, we verify $f'\notin \fa$ by computing a Gr\"{o}bner basis for $\fa$ up to degree $2n+2$; as $\deg(h_{34})>2n+2,$ the truncated Gr\"{o}bner basis will not be affected by its removal. Set 
\begin{align*}
    &\sigma_1 := y^2z + h_{12}y = xy\tau\\
    & \sigma_2 := h_{24}-\tau^{2n-2}\sigma_1=-zu\\
    &\sigma_3 := h_{13}(x-\tau) -x^2zc_3 = -z^{2n}\tau^2-z\tau^{2n+1} - xyu + y\tau u\\
    &\sigma_4:= h_{13}y + h_{12}c_1z^{2n-1}-x^2z^{2n-1}\tau = xz^{2n-1}\tau^2 + xyz\tau^{2n-1}+yz\tau^{2n}-y^2u\\
    &\sigma_5:= h_{14}(\tau-x) + x^2u = \tau^2u.
\end{align*}
We claim that $(x^2, y^2, h_{12}, h_{13}, h_{14},h_{23}, \sigma_1,\dots, \sigma_5)$ is a Gr\"{o}bner basis for $\fa$ up to degree $2n+2$. To see this, note that every $S$-polynomial associated to a pair of the listed generators whose leading monomials have least common multiple of weighted degree at most $2n+2$ reduces to zero. The ideal of leading terms up to degree $2n+2$ is therefore given by
\[
\LT_{\leq 2n+2}(\fa) = (x^2, y^2, yz, xy\tau, xz^{2n},xu,z^{2n+1},zu,z^{2n}\tau^2,xz^{2n-1}\tau^2, \tau^2u).
\]
We then check that $\LT(h_{14}y - f') = y\tau u \notin \LT_{\leq 2n+2}(\fa)$, from which we conclude $f'\notin \fa$ and thus $f\notin I+J$.

Finally, if $n=1$ then we define
\begin{align*}
    &\sigma'_i = \sigma_i & i = 1,2,3,5\\
    & \sigma'_4= \sigma_4 - z\sigma_1\\
    &\sigma'_6:= y^2(z^2+z\tau+u) +yh_{13} - z(x^2\tau - xh_{12}) -z\sigma_1 - h_{34} = u^2\\
\end{align*}
and a similar argument works instead with the Gr\"{o}bner basis 
\begin{equation*}
    (x^2, y^2, h_{12}, h_{13}, h_{14},h_{23}, \sigma_1',\dots,\sigma'_6).\qedhere
\end{equation*}
\end{proof}

\begin{lemma}\label{lemma:socle-bound}
    Let $k$ be a field of characteristic $p > 0$ and let $n\in\N$. Let $q=p^e$ and let $a,b,d\geq0$ be integers such that
    \begin{itemize}
        \item $(2n+1)a \geq d$ and
        \item $(4n+2)a+b > 4q-4$.
    \end{itemize} Put $N = q - (2n+1)a+d$. Then $x^{q+b}\tau^d\in (x^{2q}, Y^{\max(N,0)})$ in the ring $k[x,Y,\tau]/(x^2 + x\tau-Y)$.
\end{lemma}
\begin{proof}
    When $N \leq 0$ the claim is trivial, so let $N>0$. Suppose first $d\geq q$. Then we have \[x^{q+b}\tau^d\equiv x^b\tau^{d-q}(Y^q-x^{2q})\in (x^{2q}, Y^{q-(2n+1)a+d}).\] Otherwise if $d \leq q-1$, we may write
    \[
        x^{q+b}\tau^d \equiv x^{q+b-d}(Y-x^2)^d =:h.
    \]
    In the ring $\dfrac{k[x,Y]}{(x^{2q}, Y^{q-(2n+1)a+d})}$ with $\deg(x) = 1,\deg(Y) = 2$, the socle generator has degree $$\delta:=(2q-1) + 2(q-(2n+1)a + d-1).$$ Also note that $\deg(h)=q+b+d$. Using the bound $d\leq q-1$ and the assumption $(4n+2)a + b > 4q-4$, we have
    \[
    \delta - (q+b+d) = 3q - 3 - (4n+2)a + d -b\leq 4q-4 -(4n+2)a-b < 0,
    \]
    so $h\in (x^{2q}, Y^{q-(2n+1)a+d})$.
\end{proof}

\begin{lemma}\label{lemma:I+Jq_criterion}
    Let $q = p^e$. Let $\alpha:= \floor{q(m-1)/m}$. Suppose that for all $a,b\geq 0$ such that $a + b = \alpha$ we have either $b \geq \ceil{q/2}$ or $(4n+2)a + b >4q-4$. Then $f^q \in I+J^{[q]}$. \end{lemma}
    \begin{proof}
        We begin by observing that 
        \[f^q \equiv x^qy^qu^{q-\alpha}t^{(m-1)q-m\alpha}(y^2c_2-xu)^\alpha \mod g_{14}.\]
        It suffices to show that 
        \[
        x^qy^qu^{q-\alpha}(y^2c_2, xu)^\alpha\subseteq I+J^{[q]}.
        \]
        Let $a+b = \alpha$; we will show $x^{q+b}y^{q+2a}u^{q-\alpha+b}c_2^a\in I + J^{[q]}$. In what follows, we use the shorthand $\tau:= t^m$. We first suppose that $(4n+2)a+b > 4q-4$. As $c_2 \in (\tau, y)^{2n-1}$, it suffices to show that 
        \[x^{q+b}y^{q+2a}u^{q-\alpha+b}(\tau, y)^{(2n-1)a}\subseteq I+J^{[q]}.\]
        Let $0\leq d\leq (2n-1)a$ and set $Y:= yz, N:= q - (2n+1)a+d$. By \Cref{lemma:socle-bound}, we have
        \[
        u^{q-\alpha+b}(x^{q+b}y^{q+2a}y^{(2n-1)a-d}\tau^d) \in (I, y^{q+2a + [(2n-1)a-d]}(x^{2q}, y^{\max(N,0)}))\subseteq (I,x^{2q}, y^{2q}).
        \]
        In the second case, we suppose $b\geq \ceil{q/2} = q - \floor{q/2}$. We then compute
        \begin{align*}
            x^{q+b}y^{q+2a}u^{q-\alpha+b}c_2^a &\equiv x^{q+b-a}y^{q+a}z^au^{(q-\alpha)+b+a} &\mod g_{24} \\
            &\equiv x^{q+b-a}y^{q+a}z^av^q &\mod u^q-v^q\\
            &\equiv x^{q+b}y^qv^qc_1^a &\mod g_{12}\\
            &\equiv x^{q+b}y^{q-\floor{q/2}}v^{q - \floor{ q/2}}(zc_1c_3)^{\lfloor q/2\rfloor}c_1^a&\mod g_{13}\\
            &\equiv x^{q +b + \floor{q/2}}y^{q-2\floor{q/2}}v^{q-\floor{q/2}}(c_1^2c_3)^{\floor{q/2}}c_1^a &\mod g_{12}\\
            &\equiv 0&\mod x^{2q}.
        \end{align*}
    \end{proof}

    \begin{theorem}\label{thm:non-F-pure-isolated}
        Suppose one of the following holds.
        \begin{enumerate}[label=(\alph*)]
            \item $m\geq 2$, $n\geq 1$, and $p = 2$.\label{non-F-pure-isolated-a}
            \item $m=4$, $n=3,$ and  $p\equiv 3\mod 4$.\label{non-F-pure-isolated-b}
            \item $(4n+2)(1-1/2-1/m) > 7/2$.\label{non-F-pure-isolated-c}
            \item $p = 3$ and $(m,n)\in \{(3,2), (3,3), (3,4), (4,2), (5,2), (6,2)\}$.\label{non-F-pure-isolated-d}
            \item $(m,n,p)\in \{(3,4,5), (3,4,11), (5,2,5), (6,2,5),(6,2,11),(6,2,17),(6,2,23), (6,2,29)\}$.\label{non-F-pure-isolated-e}
        \end{enumerate}
    Then $R_{m,n}$ is not $F$-pure.
    \end{theorem}
    \begin{proof}
        First, we claim that the conditions above imply that there exists $q = p^e$ for which
        \begin{equation}\label{eqn:sufficient-q-bound}
        (4n+2)(q - \ceil{q/m} - (\ceil{q/2}-1)) +(\ceil{q/2}-1)>4q-4.
        \end{equation}
        In the case \ref{non-F-pure-isolated-a}, with $q = 2$ we have
        \[
        (4n+2)(2 - \ceil{2/m}  - (\ceil{2/2}-1)) + (\ceil{q/2}-1) = 4n+2 > 4q-4.
        \]
        In the case \ref{non-F-pure-isolated-b}, with $q = p = 4k+3$ we have
        \[
        (4\cdot3+2)(q - \ceil{q/4} - (\ceil{q/2}-1)) +(\ceil{q/2}-1) =16k+15 > 16k + 8 = 4q-4.
        \]
        In the case \ref{non-F-pure-isolated-c}, with $q=p^e$ we have 
        \[
        \lim_{e\to\infty} \frac{(4n+2)(q - \ceil{q/m}-(\ceil{q/2}-1)) + (\ceil{q/2}-1)}{q} =(4n+2)( 1-1/2-1/m)+1/2 > 4,
        \]
        so \eqref{eqn:sufficient-q-bound} holds for $e\gg 0$. The cases \ref{non-F-pure-isolated-d} and \ref{non-F-pure-isolated-e} can be checked by hand. 

        Let $\bar{f},\bar{J}$ denote the images of $f,J$ in $R_{m,n}$. By \Cref{lem:not-in-J-isolated}, we have $\bar{f}\notin \bar{J}$. Among all $a  +b = \floor{q(m-1)/m}$ such that $b < \ceil{q/2}$, the quantity $(4n+2)a + b$ is minimized when $b = \ceil{q/2}-1$. Consequently, \eqref{eqn:sufficient-q-bound} implies that the hypotheses of \Cref{lemma:I+Jq_criterion} are satisfied, hence $\bar{f}^q\in \bar{J}^{[q]}$. That is, $\bar{f}\in \bar{J}^F\smallsetminus \bar{J}$ and $R_{m,n}$ is not $F$-pure. 
    \end{proof}
    \begin{remark}
        \begin{enumerate}[label=(\roman*)]
            \item[]
            \item Note that condition \ref{non-F-pure-isolated-c} is satisfied, for example, when $n\geq 2$, $m\geq 3$, and $nm>13$.
            \item With finitely many exceptions, the above conditions \ref{non-F-pure-isolated-a}-\ref{non-F-pure-isolated-c} are the optimal bounds that can be obtained from \eqref{eqn:sufficient-q-bound}. 
            That is, \eqref{eqn:sufficient-q-bound} admits a solution for some $q = p^e$ if and only if $(m,n,p)$ is among the cases \ref{non-F-pure-isolated-a}-\ref{non-F-pure-isolated-e}.
        \end{enumerate}
    \end{remark}

When $2n-1$ is coprime to the characteristic, we show that the ring $R_{m,n}$ has an isolated singularity at the origin and otherwise has at worst an isolated non-$F$-regular locus. The verification of this fact is more demanding than that of its counterpart in \cref{sec:first matrix}, so we first introduce some notation that will streamline the proof.
\begin{notation}
    Set $\tau:=t^{m(2n-1)}$ and for any element $h\in S$ let 
\begin{align*}
    \rho_h& = (2n+1)h^{2n-1}+2\tau,& \xi_h&=2nh^{2n-1}+\tau.
\end{align*} Note that $\xi_y=\rho_y-c_2$ and $\xi_z=\rho_z-c_3$. Let $$\fJ=\begin{pmatrix}
        \frac{\partial}{\partial x} g_{12} &\cdots&\frac{\partial}{\partial t} g_{12}\\
        \vdots &\ddots & \vdots\\
        \frac{\partial}{\partial x} g_{34}&\cdots &\frac{\partial}{\partial t} g_{34}
    \end{pmatrix}=\begin{pmatrix}
        x+c_1&-z&-y&0&0&*\\
        zc_3&-v&c_1\xi_z&0&-y&*\\
        u&-y\rho_y&0&c_1&0&*\\
        -v&0&z\rho_z&0&-x&*\\
        -yc_2&-x\xi_y&u&z&0&*\\
        0&-zc_3\xi_y&-yc_2\xi_z&v&u&*
    \end{pmatrix}$$ denote the $6\times 6$ Jacobian matrix of the defining ideal $I\subseteq S$ of $R$. The $\frac{\partial}{\partial t}$ column will not play a role in our calculations. Then $|\fJ_{ijk,abc}|$ refers to the minor from rows $i,j,k$ and columns $a,b,c$. 
\end{notation}

\begin{proposition}
    Let $k$ be algebraically closed. 
\begin{enumerate}[label=(\alph*)]
    \item $\gcd(2n-1,p)= 1$ if and only if the localizations $R_\fp$ are regular local rings for all prime ideals $\fp\neq\fm$.\label{prop:isolated-1} 
    \item If $\gcd(2n-1,p)=p$ then the localization $R_\fp$ is an $F$-regular complete intersection for all prime ideals $\fp\in \Spec(R)\smallsetminus\{\fm\}$.\label{prop:isolated-2} 
\end{enumerate}
\end{proposition}
\begin{proof}
   The ideal $I$ has pure height three, so the singular locus of $R$ is determined by the $3\times 3$ minors of the $6\times 6$ Jacobian matrix of $I$. Let $\fa =I+I_3(\fJ)$ considered as an ideal of $S$. From the minors $|\fJ_{356,135}| = u^3$ and $|\fJ_{246,124}|=-v^3$ we see that $u,v\in\sqrt{\fa}$.
 
 We now proceed with the forward implication of case \ref{prop:isolated-1}; we will show that $x,y,z,t\in \sqrt{\fa}$. We claim that $y^{2n+3},z^{2n+3}\in\fa$. Since $|\fJ_{123,235}|=-y^3\rho_y$ and $|\fJ_{123,345}|=-y^2c_1$, we see that
\begin{align*}
    y(y^3\rho_y)-2u(c_1 y^2)+2y^2g_{14}=(2n-1)y^{2n+3}\in\fa
\end{align*}
so that $y^{2n+3}\in\fa$ since $2n-1$ is a unit. Similarly, $|\fJ_{145,234}|=-z^3\rho_z$ and $|\fJ_{145,124}|=-vz^2$ so that 
\begin{align*}
    z(z^3\rho_z)-2x(vz^2)-2z^2 g_{23} = (2n-1)z^{2n+3}\in\fa
\end{align*}
and $z^{2n+3}\in\fa$ as before. Under $S\to S/(u,v,y,z)$, the defining ideal $I$ of $R$ is identified with $(x^2+xt^m)$ and the minors $|\fJ_{123,134}|$ and $|\fJ_{145,125}|$ are identified with 
\begin{align*}
    h_1:=(x+c_1)\tau c_1^2,\quad h_2:=-x^2\tau(x+c_1) 
\end{align*}
respectively. Since $u,v,y,z\in\sqrt{\fa}$, showing that $x,t\in\sqrt{\fa}$ reduces to showing that $x,t\in \sqrt{\fb}$ where $\fb=(x^2+xt^m,h_1,h_2)k[x,t]$. Indeed, as $h_1+h_2=t^{2mn}(2x+t^m)^2$, we see that
\begin{align*}
    t^{2m(n+1)}=h_1+h_2-4t^{2mn}(x^2+xt^m)\in\fb.
\end{align*}
For $x$, observe that
\begin{align*}
    x^{2n+2} &=x^2(x^{2n}+2t^{m(2n-1)}x+t^{2mn})+h_2\\
    &=x\left(2\tau +\sum\limits_{i=0}^{2n-1}(-1)^i t^{mi}x^{2n-1-i}\right)(x^2+xt^m)+h_2\in\fb.
\end{align*}
Finally in the polynomial ring $S$, it follows from the powers of the other variables that $t^{2m(n+1)(4n+9)}\in\fa$ and $x^{(2n+2)(4n+9)}\in\fa$ so that $\sqrt{\fa}=(x,y,z,u,v,t)$ as claimed. The converse will follow from \ref{prop:isolated-2}.

For case \ref{prop:isolated-2}, we begin by writing $(2n-1) = dq$ where $q=p^e$ and $\gcd(d,p) = 1$. For each $\zeta\in k$ such that $\zeta^d=1$, consider the prime ideals
\begin{align*}
    \fP_\zeta:=(u,v,z,x+t^m,y+\zeta t^m),\quad\fQ_\zeta:=(u,v,x,y,z+\zeta t^m).
\end{align*}
We claim that $\sqrt{\fa}=\bigcap_\zeta(\fP_\zeta\cap\fQ_\zeta)$. Modulo any $\fP_\zeta$ (resp. $\fQ_\zeta$) the matrix $\fJ$ reduces to
\begin{align*}
    \begin{pmatrix}
        -t^m&0&\zeta t^m&0&0&-mt^{2m-1}\\
        0&0&0&0&\zeta t^m&0\\
        0&0&0&0&0&0\\
        0&0&0&0&t^m&0\\
        0&0&0&0&0&0\\
        0&0&0&0&0&0
    \end{pmatrix},\quad\begin{pmatrix}
        t^m&\zeta t^m&0&0&0&0\\
        0&0&0&0&0&0\\
        0&0&0&t^m&0&0\\
        0&0&0&0&0&0\\
        0&0&0&-\zeta t^m&0&0\\
        0&0&0&0&0&0
    \end{pmatrix}
\end{align*}
all of whose $3\times 3$ minors are zero. Hence (by primality) $\sqrt{\fa}\subseteq \fP_\zeta$ and $\sqrt{\fa}\subseteq \fQ_\zeta$.

Recall that $u,v\in\sqrt{\fa}$. Since $(yc_2)^2=c_1c_2u-c_2g_{14}\in\sqrt{\fa}$ and $(zc_3)^2=c_3g_{23}+xc_3v\in\sqrt{\fa}$, we also have $yc_2,zc_3\in\sqrt{\fa}$. Working in the quotient ring $T:=S/(u,v,yc_2,zc_3)$ we have $IT= (xc_1-yz)$ and
\[
\qquad \fJ
=\begin{pmatrix}
        x+c_1&-z&-y&0&0&*\\
        zc_3&-v&c_1c_3&0&-y&*\\
        u&-2yc_2&0&c_1&0&*\\
        -v&0&2zc_3&0&-x&*\\
        -yc_2&-xc_2&u&z&0&*\\
        0&-zc_2c_3&-yc_2c_3&v&u&*
    \end{pmatrix} 
    \equiv \begin{pmatrix}
        x+c_1&-z&-y&0&0&*\\
        0&0&c_1c_3&0&-y&*\\
        0&0&0&c_1&0&*\\
        0&0&0&0&-x&*\\
        0&-xc_2&0&z&0&*\\
        0&0&0&0&0&*
    \end{pmatrix}.
\]
Next, we collect the minors
\[
|\fJ_{125,345}|=-y^2z,\quad |\fJ_{123,345}| = -y^2c_1, \quad |\fJ_{145,125}|=-x^2(2x+t^m)c_2, \quad |\fJ_{123,134}|=(2x+t^m)c_1^2c_3.
\]

For now, let $\fb=(u,v,g_{12},yc_2,zc_3,y^2z,y^2c_1,(x+c_1)x^2c_2,(x+c_1)c_1^2c_3).$ Let $\fp\supseteq\fb$ be a prime ideal. We show that $\fp\supseteq \fP_\zeta$ or $\fp\supseteq \fQ_\zeta$ for some $\zeta$.
\begin{enumerate}
    \item Suppose $y\notin \fp$. As $y^2c_1, yc_2\in \fp$, we have $c_1\in \fp$ and $c_2 = \prod_\zeta (y+\zeta t^m)^q\in \fp$. Since $z\in\fp$, we have $\fP_\zeta\subseteq \fp$ for some $\zeta$.
    \item Suppose instead $y\in \fp$. As $g_{12}\in \fp$, we have $xc_1\in \fp$, hence either $x\in \fp$ or $c_1\in \fp$.
    \begin{enumerate}
        \item Suppose $x,c_1\in \fp$. Then $t^m = c_1 - x\in \fp$, so $t\in \fp$. As $z^{2n} =zc_3 - \tau z\in \fp$, we conclude $\fp = \fm$.
        \item Suppose instead $x\in \fp, c_1\notin \fp$. Then $x+c_1, c_1\notin \fp$, so $c_3\in \fp$ and hence $\fQ_\zeta\subseteq \fp$ for some $\zeta$.
        \item Finally, suppose $x\notin \fp, c_1\in \fp$. We will show this case does not occur. First, note that $x^3c_2 = (x+c_1)x^2c_2 - c_1x^2c_2\in \fp$, so $c_2\in \fp$. As $y\in \fp$, we further conclude that $t\in \fp$, but this implies that $x = c_1-t^m\in \fp$, a contradiction. 
    \end{enumerate}
\end{enumerate}

From this we conclude that $\sqrt{\fa}=\bigcap_\zeta(\fP_\zeta\cap\fQ_\zeta)$. An identical calculation to that in \cref{prop:singular-locus} shows that the completions of $R_{\fP_\zeta}$ and $R_{\fQ_\zeta}$ are $A_{p^e-1}$-rational double points over $k(t)$. By openness and homogeneity of the strongly $F$-regular locus, the proof is complete.
\end{proof}
Localizing at the homogeneous maximal ideal yields the following; note that since $R/tR$ is two-dimensional and $F$-regular, it is $\Q$-Gorenstein by \cite{Smi97} together with \cite{Lip69} and \cite{Lip78}.
\begin{corollary}
    For each prime integer $p>0$, there exists a three-dimensional local isolated singularity $(R,\fm)$ which is not $F$-pure and whose characteristic is $p$, but which admits a nonzerodivisor $t\in R$ such that $R/tR$ is toric (in particular, $F$-regular and $\Q$-Gorenstein).\label{cor:isolated}
\end{corollary}
\section{Some positive results}\label{sec:emb-dim}
The following observation shows that the phenomenon witnessed by the example of \cref{sec:second matrix}---that is, non-deformation of $F$-regularity with a $\Q$-Gorenstein isolated singularity quotient in an ambient ring with an isolated singularity---is unique to dimension three. The proof is implicit in \cite{DSS24} but we reproduce the references here for convenience.
\begin{proposition}[cf. {\cite[Corollary 5.13]{DSS24}}]\label{thm:Q-gorenstein-deformation}
Let $(R,\fm)$ be an $F$-finite local ring and let $f\in\fm$ be a nonzerodivisor such that $R/fR$ is $\Q$-Gorenstein, normal, and Cohen--Macaulay. Suppose further that $R$ and $R/fR$ are Gorenstein in codimension two.
\begin{enumerate}
    \item If $R/fR$ is strongly $F$-regular then $R$ is strongly $F$-regular.
    \item If $R/fR$ is $F$-pure then $R$ is $F$-pure.
\end{enumerate}
\end{proposition}
\begin{proof}
    The assumptions imply that $R$ is $\Q$-Gorenstein by \cite[Proposition 9.1.9]{Ish14}, so $F$-purity of $R/fR$ implies that of $R$ by \cite[Theorem 3.4]{PS23}. Moreover, all notions of $F$-regularity are equivalent by \cite[Theorem 3.3.2]{Mac96}, and $F$-regularity of $R/fR$ implies that of $R$ by \cite{AKM98}.
\end{proof}
In particular, if $R$ has dimension at least four, if $R[\frac{1}{f}]$ is Gorenstein and if $R/fR$ is strongly $F$-regular, $\Q$-Gorenstein, and has an isolated non-Gorenstein locus, then $R$ is strongly $F$-regular. The following example shows that the $\Q$-Gorenstein assumption on $R/fR$ cannot be omitted. This closely follows the methods of the previous two sections, so we only give a sketch.

\begin{proposition}\label{ex:non-Q-Gorenstein-section}
    Let $k$ be a perfect field of characteristic two and let $S = k[x,y,z,u,v,w,t]$. Consider the ideal $I$ of size two minors of the matrix
\begin{align*}
    \begin{pmatrix}
        z&u&v+t^2&y^2+xw+w^2\\
        u&v&w&x^2+xy+xz+yw+t^4
    \end{pmatrix}.
\end{align*} Let $R=S/I$. Then $t\in R$ is a nonzerodivisor such that $R/tR$ is an $F$-regular isolated singularity. However, $R$ is a non-$F$-pure isolated singularity.
\end{proposition}
\begin{proof}
That $t\in R$ is a nonzerodivisor follows from an argument similar to the proof of \Cref{lem:toric-section}. The reader can verify that $R$ and $R/tR$ are isolated singularities either by the strategy of \cref{sec:second matrix} or with \texttt{Macaulay2} \cite{M2}.

The ideal $I$ is homogeneous with respect to the weights $(2,2,2,2,2,2,1)$. Then $R/tR$ is identified with the third Veronese subring of the hypersurface
\begin{align*}
    T:=\frac{k[a,b,c,d]}{(d^7+acd^3+abc+c^2d+bd^4+ab^2+a^4b)}
\end{align*}
with respect to the grading $(1,3,3,1)$. Letting $f$ be the polynomial defining the hypersurface $T$, one sees from Fedder's criterion that $T$ is $F$-pure since the monomial $abc$ appears in $f$ with nonzero coefficient. Via similar calculations as in the previous two sections, $T$ has an isolated singularity. Since the $a$-invariant $a(T)=-1$, it follows from \cite{FW89} that $T$ is $F$-rational and hence $F$-regular. Since $R/tR$ is a direct summand of $T$, $R/tR$ is also $F$-regular. 

To see that $R$ is not $F$-pure, consider the ideal $J=(z,v,w) R$. Note that $f:=yut\not\in J$, but
\begin{align*}
    f^2 &= y^2u^2t^2=(x^2 w+xyw+xzw+yw^2+wt^4)z^2+(y^2z)v^2+(xzu+zuw)w^2\in J^{[2]}
\end{align*}
from which we see that $J$ is not Frobenius-closed. Note that $R/tR$ is not $\Q$-Gorenstein by \cref{thm:Q-gorenstein-deformation}.
\end{proof}
Our next result shows that embedding dimension six is optimal for a counterexample to $F$-regular deformation in characteristic two. This should be compared with Singh's odd-characteristic counterexample \cite{Sin99} which has embedding dimension five. We will later (partially) generalize this to rings of arbitrary dimension in characteristic two whose embedding codimension is at most two. However, we retain the low-dimensional version of the theorem both because we feel its proof is instructive and because of a subtlety involving the non-$\Q$-Gorenstein locus.

\begin{theorem}\label{thm:emb-dim-5}
    Let $(R,\fm,k)$ be an $F$-finite local ring of characteristic two. Suppose that $\dim_k \fm/\fm^2\leq 5$ and that there exists a nonzerodivisor $f\in \fm$ such that $R/fR$ is strongly $F$-regular. Then $R$ is strongly $F$-regular.
\end{theorem}
\begin{proof}
    Since $R/fR$ is $F$-regular, $R$ is normal and Cohen--Macaulay. If $\embdim(R) - \dim(R) \leq 1$ then $R$ is Gorenstein, hence $F$-regular by \cite{HH94}. If $\dim(R) \leq 2$ then $R/fR$ is regular, hence so is $R$. The only remaining case is when $\dim R = 3$ and $\embdim(R) = 5$. We may assume that $R$ is complete, with a Cohen presentation $R\cong S/I$ where $(S,\fn)$ is the power series ring $S=k\llbracket x_1,\dots, x_5\rrbracket$ and $\Ht I=2$. We may also immediately reduce to the case where $k$ is algebraically closed, in particular infinite.

    Since the two-dimensional ring $R/fR$ is $F$-rational, it has rational singularities by \cite{Smi97} and hence has multiplicity $e(R/fR)\leq \embdim(R/fR)-1$; see e.g. \cite[Remark 4.2(2)]{HW15}. It follows that $f\in\fm\smallsetminus\fm^2$. Indeed, if $f\in\fm^2$, then $\embdim(R/fR)=\embdim(R)=5$ so that $e(R/fR)\leq 4$. On the other hand, we have $4\geq e(R/fR)\geq 2e(R)$ contradicting the inequality $e(R)\geq 3$ \cite{Abh67}. It follows that $\embdim(R/fR)=4$ so that $$3\geq e(R/fR) \geq e(R) \geq 3$$

    Since $k$ is infinite and since $e(R)=3$, we may choose by \cite[Theorem 1]{Sal77} a parameter ideal $\fq\subseteq R$ such that $\fm^2=\fq\fm$. We can then compute the Cohen--Macaulay type $t(R)$ as 
    \[
    t(R) = \dim_k\Ext^3_R(k, R) = \dim_k\Ext^0_R(k, R/\fq) = \dim_k (0:_{R/\fq} \fm) = \dim_k \fm/\fq = 5-3 = 2.
    \]
    By the Hilbert--Burch theorem (e.g. as it appears in \cite[Theorem 20.15]{Eis95}) we can then present $I$ as the $2\times 2$ minors 
    $$I=I_2\begin{pmatrix}
        g_1&g_2&g_3\\h_1&h_2&h_3
    \end{pmatrix}$$ where $g_i,h_i\in S$. Now since $I\subseteq\fn^2$ and $f\not\in\fm^2$, choose a lift $\widetilde{f}\in\fn\smallsetminus\fn^2$; that is, $\widetilde{f}$ belongs to a regular system of parameters for $S$, so we may choose coordinates under which $\widetilde{f}=x_5$.

    Let $T=k\llbracket x_1,\dots, x_4\rrbracket$ and identify $R/fR\cong T/J$ for some ideal $J\subseteq T$. By \cite[Remark 2.11.8]{LMM25}, $T/J$ is a toric surface singularity. By \cite[Example 7.19]{MS05}, we may choose coordinates on $T$ so that $x_1x_3+x_2^b, x_2x_4+x_3^a\in J$. Working in the ring $T$, we have
    \begin{align*}
        \gamma:=x_1x_2x_3x_4+x_1x_3^{a+1}+x_4x_2^{b+1}+x_2^bx_3^a = (x_3^a+x_2x_4)(x_2^b+x_1x_3) \in J^2
    \end{align*}
    and there exists an element $\tilde{\gamma}\in I^2$ lifting $\gamma$ mod $x_5$. Letting $\delta_i\in S$ be the minor omitting column $i$ generating $I$, we have
\begin{align*}
\delta_1\delta_2\delta_3=g_1h_1\delta_1^2+g_2h_2\delta_2^2+g_3h_3\delta_3^2\in I^{[2]}
\end{align*}
so that $I^3\subseteq I^{[2]}$; that is, $\tilde{\gamma}\in I^2\subseteq I^{[2]}:_S I$. Since $\tilde{\gamma}x_5\notin \fn^{[2]}$, we see that $x_5(I^{[2]}:_SI)\nsubseteq\fn^{[2]}$. By Glassbrenner's criterion \cite{Gla96}, $F$-regularity of $R$ follows from $F$-regularity of $R[\frac{1}{x_5}]$. However, $R[\frac{1}{x_5}]$ is a two-dimensional $F$-pure $F$-rational ring of characteristic two; hence, it is strongly $F$-regular by \cite[Corollary 6.4]{DSPS25b}.
\end{proof}

We will need several lemmas to generalize \cref{thm:emb-dim-5} to arbitrary dimension. The following two lemmas are the keys to our strategy. If $(S,\fn)$ is a regular local ring (of any characteristic $p>0$) and $S/I$ is strongly $F$-regular for a height two ideal $I$, then $I^{(n)}=I^n$ for every $n\geq 2$ by \cite[Corollary 4.4]{GH19}. When $n=2$, this equality holds merely assuming that $S/I$ is normal and Cohen--Macaulay.

\begin{lemma}\label{lem:pd}
    Let $(S,\fn)$ be a regular local ring and let $I\in\Spec(S)$ be a prime ideal with $\Ht I=2$. Suppose $R=S/I$ is normal and Cohen--Macaulay. Then $\pd_S(S/I^2)\leq 3$ and $I^2=I^{(2)}$.
\end{lemma}
\begin{proof}
    The assumptions imply that the ideal $I$ is perfect of grade two, so $I$ is \emph{strongly Cohen--Macaulay} by \cite{AH80}; that is, all Koszul homology modules of $I$ are Cohen--Macaulay. Then by \cite[Theorem 2.2]{JU96} and the paragraph that follows it (with, in the notation of \emph{op. cit.}, $g=2$, $s=3$, and $j=2$), we have $\depth_S(S/I^2)\geq \dim S-3$. It follows from the Auslander--Buchsbaum formula that $\pd_S(S/I^2)\leq 3$.

    Now let $\fq\in \Ass_S(S/I^2)$. By the Auslander--Buchsbaum formula once more, we have $$\Ht \fq=\pd_{S_\fq}(S_\fq/(I S_\fq)^2)\leq 3.$$ If $\fq\neq I$, then $\Ht\fq=3$ so that $(S/I)_\fq$ is a one-dimensional regular local ring; hence $I S_\fq$ is generated by a regular sequence of length two so that $S_\fq/(I S_\fq)^2$ is a one-dimensional Cohen--Macaulay ring. This contradicts $\fq\in \Ass_S(S/I^2)$, hence $I^2$ is $I$-primary and $I^2=I^{(2)}$ as claimed.
\end{proof}

The following lemmas generalize the minor argument from \cref{thm:emb-dim-5}.

\begin{lemma}\label{lem:char-2-colons}
    Let $(S,\fn)$ be a regular local ring of characteristic two and let $I\in\Spec(S)$ be a prime ideal with $\Ht I=2$. Suppose that $R=S/I$ is a $d$-dimensional normal and Cohen--Macaulay local domain. Then $(I^{[2]}:_S I)=I^2$.
\end{lemma}
\begin{proof}
    Since $S/I\otimes_S F_* S\cong F_*(S/I^{[2]})$, if $a\not\in I$ then Kunz's theorem \cite{Kun69} gives that multiplication by $a^2$ (hence, by $a$) is injective on $S/I^{[2]}$. It follows that $I^{[2]}$ is $I$-primary. Writing $IS_I=(x,y)$ we have 
    \begin{align}
        (I^{[2]}:I)S_I=(x^2,y^2):(x,y)=(x,y)^2=(IS_I)^2.\label{eq:char-2-colons}
    \end{align}
     In particular, $(I^{[2]}:I)$ is proper, hence $I$-primary. Contracting \eqref{eq:char-2-colons} to $S$ and using that $I^2$ is $I$-primary (by \cref{lem:pd}) gives the stated equality.
\end{proof}

\begin{lemma}\label{lem:char-2-colons-nzd}
    Let $(S,\fn)$ be a regular local ring of characteristic two and let $I\in\Spec(S)$ be a prime ideal with $\Ht I=2$. Let $f\in\fn\smallsetminus I$ and set $J=I+(f)$. Suppose that $S/J$ is a normal and Cohen--Macaulay local domain. Then $(J^{[2]}:J)=J^{[2]}+fI^2$.
\end{lemma}
\begin{proof}
    Let $R=S/I$ and $T=S/J$, and set $K=(I^{[2]}+(f)):I$. Note that $R$ is normal and Cohen--Macaulay by deformation, and we have $I^2+(f)\subseteq K$ by \cref{lem:char-2-colons}. Since $I^2$ is $I$-primary, multiplication by $f$ is injective on $S/I^2$. It follows from \cref{lem:pd} that
\begin{align*}
    \pd_S(S/(I^2+(f)))=\pd_S(S/I^2)+1\leq 4.
\end{align*} Towards a contradiction, suppose that $K/(I^2+(f))\neq 0$ and let $$\fp\in \Ass_S(K/(I^2+(f)))\subseteq \Ass_S(S/(I^2+(f))).$$ By the Auslander--Buchsbaum formula we have $\Ht\fp=\pd_{S_\fp}(S_\fp/(I_\fp^2,f))\leq 4$. Since $J=\sqrt{I^2+(f)}\subseteq \fp$ and $\Ht J=3$, normality of $T$ gives that $T_\fp$ is a regular local ring of dimension at most one. Then $R_\fp$ is also regular, so write $I_\fp=(x,y)$ where $x,y,f$ form a regular sequence in $S_\fp$. It follows that
\begin{align*}
    K_\fp=(x^2,y^2,f):_{S_\fp}(x,y)=(x^2,xy,y^2,f)=(I^2+(f))_\fp,
\end{align*}
a contradiction. We therefore obtain
\begin{align}
    I^2+(f)&=(I^{[2]}+(f)):I\label{eq:char-2-colons-nzd-1}\\
    (I^{[2]}+(f^2)):f&=I^{[2]}+(f)\label{eq:char-2-colons-nzd-2}
\end{align}
where \eqref{eq:char-2-colons-nzd-2} follows from the fact that $f$ is regular modulo $I^{[2]}$ by \cref{lem:char-2-colons}.

We will obtain the stated equality $(J^{[2]}:J)=J^{[2]}+fI^2$ once we show that the map
\begin{align}
    \frac{I^2}{I^{[2]}+fI^2}\to \frac{(J^{[2]}:J)}{J^{[2]}}\label{eq:char-2-colons-nzd-3}
\end{align} induced by multiplication by $f$ is an isomorphism of $T$-modules. To that end, let $z\in (J^{[2]}:J)$; that is, $fz\in J^{[2]}$ and $Iz\subseteq J^{[2]}$. By \eqref{eq:char-2-colons-nzd-2}, we may write $z=a+bf$ for some $a\in I^{[2]}$ and $b\in S$. Since $Ia\subseteq I^{[2]}\subseteq J^{[2]}$, the containment $I(a+bf)\subseteq J^{[2]}$ is equivalent to $Ib\subseteq I^{[2]}+(f)$. Conversely, any $a\in I^{[2]}$ and $b\in S$ such that $Ib\subseteq I^{[2]}+(f)$ satisfy $(a+bf)J\subseteq J^{[2]}$. Using \eqref{eq:char-2-colons-nzd-1}, it follows that
\begin{align*}
    (J^{[2]}:J)&=I^{[2]}+f((I^{[2]}+(f)):I)\\
    &=I^{[2]}+f(I^2+(f))\\
    &=J^{[2]}+fI^2.
\end{align*}
This shows that the map \eqref{eq:char-2-colons-nzd-3} is surjective. Similarly, if $z\in I^2$ and $fz\in J^{[2]}=I^{[2]}+(f^2)$, we again write $z=a+bf$ for some $a\in I^{[2]}\subseteq I^2$ and $b\in S$. Then $bf\in I^2$, hence $b\in I^2$ since $I^2$ is $I$-primary. This shows that \eqref{eq:char-2-colons-nzd-3} is a $T$-module isomorphism as claimed.
\end{proof}
The following is a formal adaptation of a result of De Stefani--Polstra--Simpson whose conclusion is the same as ours assuming that the non-$F$-regular locus is isolated.
\begin{lemma}\label{lem:F-pure-F-rational}
    Let $(R,\fm)$ be a $\Q$-Gorenstein $F$-finite local domain of characteristic two. Suppose that $R$ is $F$-pure and $F$-rational. Then $R$ is strongly $F$-regular.
\end{lemma}
\begin{proof}
    Suppose that $R$ is not strongly $F$-regular, and let $\fp\in\Spec R$ be a prime ideal minimal in the non-$F$-regular locus. Then $R_\fp$ is a $\Q$-Gorenstein, $F$-pure, $F$-rational ring whose non-$F$-regular locus is $\{\fp R_\fp\}$. By \cite[Corollary 6.4]{DSPS25b} $R_\fp$ is strongly $F$-regular, a contradiction.
\end{proof}

The preceding lemmas now assemble easily to give a proof of the main theorem of this section.

\begin{theorem}\label{thm:bdd-e-dim}
Let $(R,\fm,k)$ be an $F$-finite local ring  of characteristic two. Suppose that $f\in\fm$ is a nonzerodivisor such that $R/fR$ is $F$-pure, normal, and Cohen--Macaulay. Assume that $\dim_k \fm/\fm^2 - \dim(R)\leq 2$. Then:
\begin{enumerate}[label=(\alph*)]
    \item There exists an $R$-linear map $\varphi:F_* R\to R$ such that $\varphi(F_* f)=1$. In particular, $R$ is $F$-pure.\label{thm:bdd-e-dim-1}
\end{enumerate}
Further assume that $R/fR$ is strongly $F$-regular. Then
\begin{enumerate}[resume*]
    \item $R$ is strongly $F$-regular if and only if $R[\frac{1}{f}]$ is strongly $F$-regular.\label{thm:bdd-e-dim-2}
    \item If $R_f$ is $\Q$-Gorenstein, then $R$ is strongly $F$-regular.\label{thm:bdd-e-dim-3}
\end{enumerate}
\end{theorem}
\begin{proof}
    By assumption note that $R$ is normal and Cohen--Macaulay. We may assume that $R$ is complete, with a Cohen presentation $R\cong S/I$ where $(S,\fn)$ is the power series ring $S=k\llbracket x_1,\dots, x_n\rrbracket$ and $n=\dim_k\fm/\fm^2$. The ideal $I$ is prime with $\Ht I = n-\dim(R)$. We abuse notation and conflate $f$ with a lift thereof to $S$. Let $J=I+(f)\subseteq S$.

    Suppose first that $\Ht I=2$. By Fedder's criterion \cite{Fed83}, $(J^{[2]}:J)\nsubseteq \fn^{[2]}$ so that $fI^2\nsubseteq \fn^{[2]}$ by \cref{lem:char-2-colons-nzd}. By \cref{lem:char-2-colons}, this yields $f(I^{[2]}:I)\nsubseteq \fn^{[2]}$. This is equivalent to the existence of a map $\varphi\in \Hom_R(F_* R,R)$ such that $\varphi(F_* f)=1$. It follows, for example from \cite[Example~2.13]{Sch10}, that $R$ is $F$-pure. If $\Ht I=1$ then write $I=(g)$ where $f,g$ is a regular sequence. The same argument as above shows that $fg\not\in \fn^{[2]}$, supplying the desired splitting; if $I=(0)$ then just note $f\not\in\fn^{[2]}$. This proves \ref{thm:bdd-e-dim-1}. The assertion \ref{thm:bdd-e-dim-2} follows at once from \ref{thm:bdd-e-dim-1} and \cite[Theorem~3.11]{MP25}. Since $R$ is $F$-rational by \cite[Theorem 4.2]{HH94}, we see that \ref{thm:bdd-e-dim-3} follows immediately since $R_f$ is strongly $F$-regular by \cref{lem:F-pure-F-rational}. 
\end{proof}

\section{Characteristic zero}\label{sec:zero}
\begin{setting}\label{setting:notation-zero}
    Let $k$ be an algebraically closed field of characteristic zero. For $m\geq 2$ and $n\geq 1$,  define $\fM_{m,n}$ and $R_{m,n}$ as in \Cref{setting:notation} over $k$. 
\end{setting}
In this setting, $t$ is a nonzerodivisor in $R_{m,n}$ by the proof of \cref{lem:toric-section} (which does not require prime characteristic).

We briefly clarify our conventions for singularities of pairs in characteristic zero; a standard reference is \cite[Chapter 9]{Laz04}.
\begin{definition}[{\cite[Definition 7.1 and Proposition 7.2]{dFH09}}]
    Let $X$ be a normal variety over an algebraically closed field of characteristic zero and let $\Delta\geq 0$ be an effective $\Q$-divisor on $X$.
    \begin{enumerate}
    \item We say that the pair $(X, \Delta)$ is \textit{log canonical (lc)} if $K_X+\Delta$ is $\Q$-Cartier and for some (equivalently any) log resolution $\pi: Y\to X$, we have
    \[
    \pi^*(K_X+\Delta) = K_Y +\sum_{i=1}^N a_iE_i,
    \]
    where $E_1+\dots+E_N$ is a simple normal crossings divisor and $a_i\leq 1$ for all $i$. If instead $a_i < 1$ for all $i$, we say that the pair $(X, \Delta)$ is \textit{Kawamata log terminal (klt)}. When $K_X$ is $\Q$-Cartier, we say that $X$ is log canonical (klt) if the pair $(X, 0)$ is log canonical (resp. klt).
    \item We say that $X$ is \textit{of log canonical type} (respectively, \emph{of klt type}) if $X$ admits an effective $\Q$-divisor $\Delta\geq 0$ such that $(X, \Delta)$ is log canonical (resp. klt). 
    \end{enumerate}
\end{definition}

\begin{theorem}\label{thm:not-lc-type}
    When $m\geq 2$ and $mn\geq 4$, the variety $X:=\Spec R_{m,n}$ is not of log canonical type. When $m\geq 3$, $X$ is not of klt type. 
\end{theorem}
To prove \Cref{thm:not-lc-type}, we will construct a sequence of maps
\[
\Spec C \xrightarrow{\text{finite and quasi-\'etale}} \widetilde{Y_1} \xrightarrow{\text{open immersion}} \widetilde{Y} \xrightarrow{\text{proper, birational, and small}} X
\]
where $\Spec C$ is a hypersurface. Both log canonical type and klt type ascend along each of these morphisms; we show that $\Spec C$ is not of log canonical type when $mn\geq 4$ and is not of klt type when $m\geq 3$, implying the same of $X$.

By \textit{quasi-\'etale}, we mean that $\Spec C\to \widetilde{Y_1}$ is \'{e}tale in codimension one. By \textit{small}, we mean that the exceptional locus of $\widetilde{Y}\to X$ has codimension at least two in $\widetilde{Y}$.
\begin{lemma}\label{lemma:quotient-presentation}
     Let $C = k[t,b,d,h]/(t^m + b^{2n+1}  - d^{2n+1} h)$. Let $Y$ denote the blowup of $X$ along $(u, x^{2n})$ and $Y_1$ the affine chart $\Spec {R_{m,n}[\frac{u}{x^{2n}}]}$. There exists an action of $G:= \Z/({2n+1}) ({2n} )\Z$ on $\Spec C$ whose quotient is isomorphic to the normalization $\widetilde{Y_1}$ of $Y_1$. 
\end{lemma}
\begin{proof}
    Identify $G\cong \Z/(2n+1) \Z\oplus \Z/2n\Z$ as the subgroup of $k^\times$ generated by primitive roots of unity $\zeta, \eta$ of orders ${2n+1}$ and ${2n}$ respectively. With this description, we define 
    \begin{equation}\label{eqn:group-action}
    (i,j)\cdot (t,b,d,h) := (t, \zeta^ib, \zeta^i\eta^jd, \eta^{-j}h).  
    \end{equation}
    Consider the map $\varphi: R_{m,n}\to C$ defined by
    \begin{align*}
    \varphi(t) = t \qquad\qquad\qquad\qquad &\varphi(x) = b^{2n+1}  & \qquad\varphi(y) = b^{{2n} }dh\\
    \varphi(z) = bd^{{2n} } \qquad\qquad\qquad\qquad & \varphi(u) = b^{({2n+1}) ({2n} )}h^{{2n} } \qquad & \varphi(v) = d^{2n(2n+1)}.
    \end{align*}
     To see that $\varphi$ is well-defined, we lift $\varphi$ to $\tilde{\varphi}:k[x,y,z,u,v,t]\to k[t,b,d,h]$ and check that $\tilde{\varphi}$ carries each $2\times 2$ minor relation in the defining ideal of $R_{m,n}$ into the ideal $(t^m + b^{2n+1}  - d^{2n+1} h)$. We compute
    \[
    \widetilde{\varphi}(\mathfrak{M}_{m,n}) = \begin{pmatrix}
        b^{2n+1}  + t^m & bd^{{2n} } & d^{2n(2n+1)} & (b^{({2n} )}dh)^{{2n} }\\
        b^{{2n} }dh & b^{2n+1}  & (bd^{{2n} })^{{2n} } & (b^{2n+1}h)^{2n}
    \end{pmatrix}\equiv \begin{pmatrix}
        d^{2n+1} h & bd^{{2n} } & d^{2n(2n+1)} & (b^{({2n} )}dh)^{{2n} }\\
        b^{{2n} }dh & b^{2n+1}  & (bd^{{2n} })^{{2n} } & (b^{2n+1}h)^{{2n} }
    \end{pmatrix}
    \]
    mod $(t^m+b^{2n+1}  - d^{2n+1} h)$, and the $2\times 2$ minors clearly vanish. Note also that $\varphi(R_{m,n})\subseteq C^G$ by definition.

    Next, we argue that $\varphi$ is injective. As $R_{m,n}$ is a three-dimensional domain, it suffices to show that $\mathrm{Frac}(\mathrm{im}(\varphi))$ has transcendence degree three over $k$. Note that $h = \frac{t^m + b^{2n+1} }{d^{2n+1} }$ in $\mathrm{Frac}(C)$, so $\mathrm{Frac}(C) = k(t,b,d)$ and the elements $t,b,d$ are algebraically independent over $k$. We then see that $t,bd^{{2n} },d^{2n(2n+1)}\in \mathrm{Frac}(\mathrm{im}(\varphi))$ are algebraically independent, hence $\mathrm{Frac}(\mathrm{im}(\varphi))$ has transcendence degree at least $3$ over $k$ and $\varphi$ is injective. In fact, one sees that $\mathrm{Frac}(\mathrm{im}(\varphi)) = \mathrm{Frac}(C)^G$ since $\mathrm{Frac}(C)$ has degree $(2n+1) ({2n} )$ over both. 

    The map $\varphi$ extends naturally to $R_{m,n}[\frac{u}{x^{{2n} }}]$ and is well-defined, injective, and $G$-equivariant. In fact, $C$ is finite over the image of $R_{m,n}[\frac{u}{x^{{2n} }}]$: 
    \[
    t = \varphi(t), \qquad b^{2n+1}  = \varphi(x),\qquad d^{2n(2n+1)} = \varphi(v), \qquad h^{{2n} } = \varphi\left(\frac{u}{x^{{2n} }}\right).
    \]
    Moreover, the singular locus $V(t,b,d)$ of $C$ has codimension two, so $C$ is normal by Serre's criterion. It follows that $C^G$ is the normalization of $R_{m,n}[\frac{u}{x^{{2n} }}]$.
\end{proof}
\begin{lemma}\label{lemma:free-in-codim-1}
    The action of $G$ on $\Spec C$ in \Cref{lemma:quotient-presentation} is free in codimension one.
\end{lemma}
\begin{proof}
    Let $(t,b,d,h)\in \Spec C$ be a closed point fixed by a non-identity element $(i,j)\in G$. Then $d = 0$ because otherwise $d \neq \zeta^i\eta^j d$. We now consider, for each $(i,j)\neq (0,0)$ in $G$, the fixed locus $(\Spec C)^{(i,j)}\subseteq \Spec C$ which is contained in $\{d = 0\}$ by the above.
    
    If $i = 0$ then $j\neq 0$. As $\eta^{-j}\neq 1$, any fixed point of $(i,j)$ must have $h=0$, so $(\Spec C)^{(i,j)} \subseteq \{d = h = 0\}$. On the other hand, if $i\neq 0$ then similarly $(\Spec C)^{(i,j)}\subseteq \{d = b = 0\}$. 
    Therefore, the union of the fixed loci of the nonidentity elements of $G$ has codimension at least two in $\Spec C$. 
\end{proof}
\begin{lemma}[cf. {\cite[Proposition 5.20]{KM98}}]
    Let $Z, W$ be normal varieties over a field of characteristic zero. Let $\pi: W\to Z$ be a dominant, generically finite morphism that is \'{e}tale at every codimension-one point $w\in W$. Suppose that $\pi$ is finite, or proper and birational. If $Z$ is of log canonical type (resp. of klt type), then so is $W$.\label{lemma:lc-ascent}
\end{lemma}
\begin{proof}
Let $\Delta\geq 0$ be an effective $\Q$-Weil divisor on $Z$ such that $K_Z+\Delta$ is $\Q$-Cartier and $(Z, \Delta)$ is log canonical (resp. klt). Let $U\subseteq Z$ denote the smooth locus, whose complement has codimension at least two in $Z$. The assumptions on $\pi$ imply that the complement of $\pi^{-1}(U)$ has codimension at least two in $W$, so we may pull back $\Delta$ as an effective $\Q$-Weil divisor: for $M\in \Z^+$ such that $D:=M\Delta$ is a Weil divisor, let $D_W$ denote the closure of $(\pi|_{\pi^{-1}(U)})^*(D|_U)$ in $W$ and define $\Delta_W := \frac{1}{M}D_W$. Since $\pi$ is \'{e}tale at every codimension one point of $W$, it follows that $\pi^*(K_Z+\Delta) = K_W+\Delta_W$. The claim now follows in the proper and birational case and the finite case by \cite[Lemma 3.10 and Proposition 3.16]{Kol96} respectively.
\end{proof}

Before we prove \Cref{thm:not-lc-type}, we recall the \textit{log canonical threshold}. Let $k$ be an algebraically closed field of characteristic zero and let $f\in k[x_1,\dots, x_n]\smallsetminus\{0\}$. The log canonical threshold $\mathrm{lct}(f)$ (at the origin) is the supremum of all $t>0$ such that the pair $(\A^n, t\mathrm{div}(f))$ is log canonical at the origin. In the case of a monomial $f = x_1^{a_1}\dots x_n^{a_n}$, note that since the support of $\mathrm{div}(f)$ has simple normal crossings, we have $\mathrm{lct}(f) = \min_i\{\frac{1}{a_i}\mid a_i>0\}$ by definition.

\begin{proof}[Proof of \cref{thm:not-lc-type}]
In what follows, we adopt the notation of \Cref{lemma:quotient-presentation}. The quotient map associated to a free group action is \'etale, so by \Cref{lemma:free-in-codim-1}, the map $\Spec C\to \widetilde{Y_1}$ satisfies the hypotheses of \Cref{lemma:lc-ascent}. We argue that $\widetilde{Y}\to X$ is proper, birational and small, from which the hypotheses of \Cref{lemma:lc-ascent} follow. To see this, we define the node $A = k[u,v, \alpha, \beta]/(uv-\alpha\beta), X':=\Spec A$, and the map $\psi: A\to R_{m,n}$ via 
\[
\psi(u) = u\qquad  \psi(v) = v, \qquad \psi(\alpha) = x^{2n}, \qquad \psi(\beta) = (x+t^m)^{2n}.
\]
This map is well-defined since $uv=(yz)^{2n}=x^{2n}(x+t^m)^{2n}$ and evidently finite because it maps the homogeneous system of parameters $(u,v,\alpha+\beta)$ to the homogeneous system of parameters $(u,v,x^{2n}+(x+t^m)^{2n})$.

Let $Y' = \mathrm{Bl}_{(u, \alpha)}X'$ and $\pi': Y'\to X'$. By \cite[Exercise IV.30]{EH00}, the exceptional locus $\mathrm{Exc}(\pi')$ has codimension two in $Y'$. By \cite[\href{https://stacks.math.columbia.edu/tag/080E}{Tag 080E}]{sta18}, there is a commutative diagram 
\begin{equation*}
    \begin{tikzcd}
        Y\arrow[rr,"\text{closed immersion}"]\arrow[drr,"{\text{blowup along } (u,x^{2n})}"'{sloped}] && X\times_{X'} Y'\arrow[r]\arrow[d]&Y'\arrow[d,"{\text{blowup along } (u,\alpha)}"]\\
        &&X\arrow[r,"\text{finite}"']&X'
    \end{tikzcd}
\end{equation*}
As $X\to X'$ is finite, so is the base change $X\times_{X'} Y'\to Y'$. The normalization map is finite as well, so $\widetilde{Y}\to Y'$ is finite. It follows that the exceptional locus of $\widetilde{Y}\to X$, which is finite over the exceptional locus of $Y'\to X'$, has codimension at least two in $\widetilde{Y}$.

Restricting to the open set $\widetilde{Y_1}$ (cf. \cite[Proposition 4-4-4]{Mat02}), $\widetilde{Y_1}$ is of log canonical (resp. klt) type whenever $\widetilde{Y}$ is. Combined with \Cref{lemma:lc-ascent}, this shows that $\Spec C$ is of log canonical type whenever $X$ is. As $K_C$ is Cartier, $\Spec C$ is then log canonical at the origin, which by inversion of adjunction \cite{Kaw07} is equivalent to log canonicity at the origin of the pair \[(\Spec k[t,b,d,h], \mathrm{div}(t^m + b^{2n+1}  - d^{2n+1} h)).\] We compute the log canonical threshold of this pair using \cite[Proposition 8.21]{Kol96}:
\begin{align*}
\mathrm{lct}(t^m + b^{2n+1}  - d^{2n+1} h) &= \min(1, \mathrm{lct}(t^m) + \mathrm{lct}(b^{2n+1} ) + \mathrm{lct}(d^{2n+1} h)) \\
&= \min\left(1, \frac{1}{m} + \frac{2}{{2n+1} }\right).
\end{align*}
It follows that $\Spec C$ is log canonical if and only if $\frac{1}{m}  + \frac{2}{{2n+1} } \geq 1$, which for $m\geq 2$ holds if and only if $mn\leq 3$.

As klt type implies log canonical type, the only case that remains is to show that $R_{3,1}$ is not of klt type. This will follow from $C$ having a localization which is standard-graded with $a$-invariant zero, by Watanabe's criterion. Indeed, observe that $$C\otimes_{k[h]} k(h)\cong k(h)[t,b,d]/(t^3+b^3-d^3 h)$$ is a standard-graded normal hypersurface with $a(C\otimes_{k[h]} k(h))=0$. Therefore $C\otimes_{k[h]} k(h)$ does not have rational singularities by \cite[Theorem 2.2]{Wat83}, hence neither does $C$. It follows that $\Spec C$ is not klt, e.g. by \cite[Theorem 5.22]{KM98}. Arguing as above, we obtain that $R_{3,1}$ is not of klt type.

\end{proof}

\section{Mixed characteristic}\label{sec:mixed}
Following \cite{BMPSTWW26}, a Noetherian local ring $(R,\fm,k)$ with a prime $p\in \fm$ is \emph{perfectoid pure} if there exists a perfectoid $R$-algebra $B$ such that $R\to B$ is a pure morphism. Note that if $R$ has prime characteristic, then $R$ is perfectoid pure if and only if $R$ is $F$-pure, taking $B=\rperf$ (see \cite[Remark 4.3]{BMPSTWW26}). For background on perfectoid rings, the reader may refer to \cite{BIM19}. However, the main input that we will use from the theory of perfectoid rings can be isolated to the following Brian\c{c}on--Skoda type theorem.

\begin{theorem}[{\cite[Corollary 3.20]{MMRGS26}}] \label{thm:MMRS}
    Let $B$ be a perfectoid ring and let $J=(f_1,\dots, f_n)\subseteq B$ be an ideal. Then for every integer $m\geq 1$, $\overline{J^{n+m}}\subseteq J^m$.
\end{theorem}

We can now describe a family of examples in mixed characteristic showing that perfectoid purity does not deform.

\begin{definition}\label{def:perfd-pure-example}
    Let $r\geq 4$ be an integer and let $p$ be a prime such that $p\nmid r$. Let $g(t)=\sum\limits_{i=0}^r c_i t^i\in \Z_p[t]$ be a monic polynomial of degree $r$ whose reduction $\overline{g}\in \F_p[t]$ is irreducible. Define the local ring
\begin{align*}
    R_{p,g}:=\frac{\Z_p\llbracket x_0,\dots, x_{r-1}\rrbracket}{I_2\begin{pmatrix}
        x_0 & x_1 & \cdots & x_{r-2} & x_{r-1}\\
        x_1 & x_2 & \cdots & x_{r-1} & p^r - \sum\limits_{i=0}^{r-1} c_i x_i
    \end{pmatrix}}.
 \end{align*}
For example, if $p$ is odd then we may take $r=4$ and let $g$ be the lift of any monic irreducible quartic over $\F_p$. 
\end{definition}
For concreteness, take $p=5$ and $g=t^4-2$; then 
\begin{align*}
    R_{5,t^4-2}=\frac{\Z_5\llbracket x,y,z,w\rrbracket}{I_2\begin{pmatrix}
        x&y&z&w\\ y&z&w&2x+5^4
    \end{pmatrix}}.
\end{align*}When $p=2$, one can take
\begin{align*}
    R_{2,t^5+t^2+1} = \frac{\Z_2\llbracket x,y,z,u,v\rrbracket}{I_2\begin{pmatrix}
        x&y&z&u&v\\
        y&z&u&v&2^5-x-z
    \end{pmatrix}}.
\end{align*}

Let $R=R_{p,g}$. We will find a quasi-\'{e}tale extension $R\to S$ where $S$ is a hypersurface which is not perfectoid pure, and then invoke the following result to conclude that $R$ is not perfectoid pure. Recall from the previous section that the extension $R\to S$ is \emph{quasi-\'{e}tale} if it is \'{e}tale in codimension one.

\begin{theorem}[{\cite[Corollary 5.9]{BMPSTWW26}}] \label{thm:quasi-etale}
    Let $(R,\fm)\to (S,\fn)$ be a split quasi-\'{e}tale extension of complete local normal domains. If $R$ is perfectoid pure, then $S$ is perfectoid pure.
\end{theorem}

\begin{theorem}
    Let $R=R_{p,g}$ be as in \cref{def:perfd-pure-example}. Then $R$ is a two-dimensional normal $\Q$-Gorenstein complete local domain which is not perfectoid pure. However, $R/pR$ is $F$-pure.\label{thm:perfd-pure-example}
\end{theorem}
\begin{proof}
    Let $A = \Z_p\llbracket s,w\rrbracket$, taken with the $\Z/r\Z$-grading given by $\deg(s)=\deg(w)=1$ and where elements of $\Z_p$ have degree zero. Then the degree zero component $A_0$ is the completion of the $r$\ts{th} Veronese subring of $\Z_p[s,w]$, so admits the presentation
    $$\frac{\Z_p\llbracket x_0,\ldots, x_r\rrbracket}{I_2\begin{pmatrix}
        x_0&x_1&\cdots&x_{r-1}\\
        x_1&x_2&\cdots&x_r
    \end{pmatrix}}\cong A_0$$
    via $x_i\mapsto s^i w^{r-i}$. We now homogenize $g(s)$ with respect to $w$, letting $G=\sum\limits_{i=0}^r c_i s^i w^{r-i}\in \Z_p\llbracket s,w\rrbracket.$ Letting $S = \frac{\Z_p\llbracket s,w\rrbracket}{(G-p^r)}$, we can then eliminate $x_r$ and identify $$R\cong \frac{A_0}{(G-p^r)A_0}\cong S_0.$$  Note that $R\subseteq S$ is finite and split via projection onto the degree zero component $R$.

     Define $L=\F_p[t]/(\overline{g})$, a field (recall that we are assuming that $\overline{g}$ is irreducible). The element $p$ is a nonzerodivisor in $S$ since $S$ is free over $\Z_p\llbracket w\rrbracket$. The inclusion
    \begin{align}
        S/pS\hookrightarrow L\llbracket w\rrbracket,\quad s\mapsto tw\label{eq:L-inclusion}
    \end{align}
     then shows that $S/pS$, and hence $S$, is a domain.

    Letting $\tau=w^r$, we may identify $R/pR\cong \F_p+ \tau L\llbracket \tau\rrbracket=:D$; indeed, $\{1,t,\cdots, t^{r-1}\}$ is an $\F_p$-basis for $L$ and restricting the inclusion \eqref{eq:L-inclusion} to $R/pR$ gives the desired isomorphism.

    We next show that $S$ is normal. Observe that in $S$ we have the identity
    \begin{align}
        s\frac{\partial G}{\partial s} + w\frac{\partial G}{\partial w}=rG = rp^r.\label{eq:euler}
    \end{align} If $\fp\in \Spec(S)$ is a height one prime such that $p\not\in \fp$, then it follows from \eqref{eq:euler} that either $\frac{\partial G}{\partial s}$ or $\frac{\partial G}{\partial w}$ is a unit in $S_\fp$, hence $S_\fp$ is regular by \cite[\href{https://stacks.math.columbia.edu/tag/07PF}{Tag 07PF}]{sta18}. On the other hand, if $\fp=(p)$ then $S_\fp$ is regular because its maximal ideal is principal. It follows from Serre's criterion that $S$ is normal, hence so too is $R$ by \cite[Proposition 6.15(b)]{HR74} since $R\subseteq S$ splits. This then shows that $R$ is $\Q$-Gorenstein by \cite[Theorem 0.11]{Sai86}.

    We show next that $R\subseteq S$ is quasi-\'{e}tale. Note that the punctured spectrum $\Spec(S)\smallsetminus\{(p,s,w)\}$ is equal to $D_S(s)\cup D_S(w)$. Also, inverting either $w^r$ or $s^r$ preserves the $\Z/r\Z$-grading so that
    \begin{align*}
        S[1/w]&\cong \frac{R[1/w^r][z]}{(z^r-w^r)}\\
        S[1/s]&\cong \frac{R[1/s^r][z]}{(z^r-s^r)}.
    \end{align*}
    Moreover, $\frac{\partial}{\partial z}(z^r-w^r)=rz^{r-1}$ is a unit since $p\nmid r$ so that $R\subseteq S$ is \'{e}tale over every point of $D_S(w)$ (and similarly over every point of $D_S(s)$). Since $\dim R=\dim S=2$, the extension is quasi-\'{e}tale.

    The ring $D$ is $F$-pure by restricting the usual $p^{-1}$-linear map \begin{align*}
        \Phi\left(F_*\left(\sum\limits_{i\geq 0}a_i \tau^i\right)\right)=\sum\limits_{i\geq 0} a_{pi}^{1/p}\tau^i
    \end{align*} to $F_*D\to D$. However, we note that $D$ is not normal since $t=\frac{t\tau}{\tau}\in \Frac(D)$ is integral over $D$.

    Consider the ideal $J=(s,w)S$. Since $S/J\cong \Z_p/(p^r)$, we see that $p^3\not\in J$ since $r\geq 4$. Now let $B$ be a perfectoid $S$-algebra. In the hypersurface $S$ we have $p^{3r}=G^3\in J^{3r}$ so that $p^3$ is integral over $(JB)^3$. It follows from \cref{thm:MMRS} that $p^3\in JB$, and hence $S\to B$ is not pure; that is, $S$ is not perfectoid pure. Finally, it follows from \cref{thm:quasi-etale} that $R$ is not perfectoid pure.
\end{proof}
We can now extend \cref{thm:bdd-e-dim} to the (unramified) residual characteristic two setting. This will follow from the results of \cref{sec:emb-dim} together with the following deformation result in the complete intersection case.
\begin{theorem}[{\cite[Theorem 6.6]{BMPSTWW26}}]
    Let $(R,\fm,k)$ be a Noetherian local complete intersection with $\Char(k)=p>0$. If $f\in \fm$ is a nonzerodivisor such that $R/fR$ is perfectoid pure, then $R$ is perfectoid pure.\label{thm:perfd-pure-deform-CI}
\end{theorem}

\begin{theorem}
    Let $(R,\fm, k)$ be a $2$-torsion-free local ring of mixed characteristic $(0,2)$ such that $2\in\fm\smallsetminus\fm^2$ and $\dim_k \fm/\fm^2 - \dim(R)\leq 2$. If $R/2R$ is $F$-pure, Cohen--Macaulay, $F$-finite, and normal, then $R$ is perfectoid pure.\label{thm:perfd-pure-emb-dim-2}
\end{theorem}
\begin{proof}
    By assumption, $R$ is normal and Cohen--Macaulay. By \cite[Lemma 4.8]{BMPSTWW26} we may assume that $R$ is complete with a Cohen presentation $R\cong T/\fa$, where $T = V\llbracket x_1,\ldots, x_n\rrbracket$ is a power series ring over an unramified DVR $V$. Since $2\not\in\fm^2$, we have that $\Ht \fa = \dim_k \fm/\fm^2 - \dim(R)\leq 2$. If $\Ht \fa \leq 1$ then the result follows from \cref{thm:perfd-pure-deform-CI}, so let $\Ht \fa =2$. Consider the regular local ring $S:=T/2T$ with maximal ideal $\fn$, and let $I:=(\fa+2T)/2T$. Then $R/2R = S/I$, and \cref{lem:char-2-colons} together with Fedder's criterion shows that
    $$I^2 = (I^{[2]}:_S I)\nsubseteq \fn^{[2]}.$$ Therefore, let $a,b\in I$ such that $ab\not\in\fn^{[2]}$. Then $a,b$ form a regular sequence in $S$. Choose lifts $y,z\in \fa$ of $a$ and $b$ and consider the complete intersection $A:=T/(y,z)$. Since $A/2A\cong S/(a,b)$ and $$(a^2,b^2):_S(a,b) = (a^2,ab,b^2)\nsubseteq\fn^{[2]},$$ we see that $A/2A$ is $F$-pure. By \cref{thm:perfd-pure-deform-CI}, it follows that $A$ is perfectoid pure.

    Finally, set $\fp:=\ker(A\twoheadrightarrow R) = \frac{\fa}{(y,z)}$, a minimal prime of $A$ since $\dim(A) = \dim(T)-2=\dim(R).$ Therefore, $R\cong A/\fp$ is perfectoid pure by \cite[Proposition 2.20 and Corollary 2.36]{Fay25} together with the proof of \cite[Corollary 2.33]{Fay25}.
\end{proof}

In view of the $F$-regular portion of \cref{thm:bdd-e-dim}, it is tempting to promote \cref{thm:perfd-pure-emb-dim-2} to a statement about BCM-regularity of $R$ provided that $R/2R$ is $F$-regular. We do not attempt this here for a number of reasons; for one, we do not know whether an appropriate analogue of \cref{lem:F-pure-F-rational} holds in (mixed) residual characteristic two. The ambient ring $R$ will be BCM-rational by \cite[Proposition 3.4]{MS21} and perfectoid pure, but even if $R$ has an isolated singularity we do not know whether $R$ is then BCM-regular.

By modifying \cref{thm:perfd-pure-example} we can show that the normality assumption on $R/2R$ in \cref{thm:perfd-pure-emb-dim-2} cannot be omitted, even for domains with embedding codimension two. Indeed, we will use the two-dimensional ring $$R = \frac{\Z_2\llbracket x,y,z\rrbracket}{I_2\begin{pmatrix}
        x&y&z\\ y&z&2^6-x-y
    \end{pmatrix}}.$$
\begin{proposition}
    The ring $R$ above is not perfectoid pure, but $R/2R$ is $F$-pure. 
\end{proposition}
\begin{proof}
    Consider the hypersurface $S =\frac{\Z_2\llbracket s,w\rrbracket}{(s^3+sw^2+w^3-2^6)}$ with the $\Z/3\Z$-grading given by $\deg(s)=\deg(w)=1$ and $\deg(\Z_2)=0$. By the same argument as in \cref{thm:perfd-pure-example}, we have that $R\cong S_0$, $R\subseteq S$ is quasi-\'{e}tale, $R/2R$ is $F$-pure, and $R$ and $S$ are both normal. Moreover, $R$ is $\Q$-Gorenstein by \cite[Theorem 0.11]{Sai86}.
    
    Towards a contradiction, suppose that $S$ is perfectoid pure. By \cite[Lemma 4.5]{BMPSTWW26}, there exists a perfectoid $S$-algebra $B$ such that $S\to B$ is pure and such that $s$ and $w$ have square roots in $B$. Let $a,b\in B$ such that $a^2=s$ and $b^2=w$, and let $J=(a,b)B$. Then $2^6 = a^6+a^2b^4+b^6\in J^6$, so $(2^5)^6=(2^6)^5\in J^{30}=(J^5)^6$. It follows that $2^5\in \overline{J^5}$. Taking $n=2$ and $m=3$ in \cref{thm:MMRS} gives $$2^5\in \overline{J^5}\subseteq J^3\subseteq (s,w)B.$$ But $S/(s,w)S\cong \Z_2/(2^6)$, so $2^5\not\in (s,w)S$ which contradicts purity of $S\to B$. It follows from \cref{thm:quasi-etale} that $R$ is not perfectoid pure.
\end{proof}

\printbibliography

\end{document}